\pdfoutput=1
\documentclass[11pt,letterpaper]{article}

\usepackage[margin=0.90in]{geometry}
\usepackage[T1]{fontenc}
\usepackage[utf8]{inputenc}
\usepackage{amsmath}
\usepackage{newtxtext,newtxmath}
\usepackage[nopatch=footnote]{microtype}
\usepackage{graphicx}
\usepackage{booktabs}
\usepackage{array}
\usepackage{longtable}
\usepackage{xcolor}
\usepackage{setspace}
\usepackage{placeins}
\usepackage{etoolbox}
\usepackage{cite}

\makeatletter
\renewcommand\@biblabel[1]{[#1]}
\makeatother
\usepackage[hidelinks,bookmarks=true,bookmarksnumbered=true]{hyperref}
\usepackage[font=small,labelfont=bf,labelsep=period]{caption}

\definecolor{inkdark}{HTML}{100716}
\definecolor{inkrule}{HTML}{C6CDD8}

\makeatletter
\renewcommand\section{\@startsection{section}{1}{\z@}%
  {-1.30em plus -0.25em minus -0.15em}%
  {0.42em plus 0.1em}%
  {\large\sffamily\bfseries\color{inkdark}}}
\renewcommand\subsection{\@startsection{subsection}{2}{\z@}%
  {-1.00em plus -0.2em minus -0.1em}%
  {0.28em plus 0.08em}%
  {\normalsize\sffamily\bfseries\color{inkdark}}}
\makeatother

\begin{document}
\begin{flushleft}
{\Large\sffamily\bfseries Physical symmetry, non-commuting operator order, and the autonomous discovery of optimization algorithms}\\[10pt]

{\normalsize
Zhaori Bi\textsuperscript{1}\\[4pt]
\textsuperscript{1}College of Integrated Circuits \& Micro-Nano Electronics, Fudan University, Shanghai 200433, China\\
E-mail: \texttt{zhaori\_bi@fudan.edu.cn}
}\\[8pt]

\end{flushleft}

\vspace{4pt}
\noindent\textcolor{inkrule}{\rule{\textwidth}{0.8pt}}
\vspace{6pt}

\noindent{\sffamily\bfseries Abstract}\par\vspace{2pt}
\begin{singlespace}
\noindent Automated discovery of numerical optimization algorithms is limited from two sides: hand-coded component libraries are confined to preset variable structures, and unconstrained symbolic search is overwhelmed by dimensionally inconsistent or algebraically duplicate expressions. We construct a typed operator algebra that enforces state-space compatibility and physical dimensional balance by construction and merges equivalent expressions only when their mathematical premises hold. Because standard algorithmic transformations do not commute, a solver depends on the order in which operations are composed, rather than solely on the set of problem attributes. With top-down type-guided generation and diversity-preserving evolution (and no classical templates), our search finds a self-regularized rank-one secant update. Replacing the gradient difference $y$ by the updated gradient $g^+$ inside $s - Hy$ in the classical symmetric rank-one denominator preserves positive definiteness on convex quadratics, satisfies an explicit finite-step superlinear convergence bound, and more than doubles the positivity margin on smooth nonlinear convex objectives. The search also identifies three sensitivity regimes for algorithm constants: flat scale invariants, smooth basins, and discrete integer cusps. Finally, motivated by a quotient-space generalization bound that factors out unit changes, we compile symmetry-preserving operators into matrix-free solvers and construct a rank-based online method for derivative-free problems. Both remove unit-rescaling failure across partial differential equation control, structural topology, and analog circuit design.
\end{singlespace}
\vspace{6pt}\noindent\textcolor{inkrule}{\rule{\textwidth}{0.8pt}}\vspace{8pt}

Scientific computing tasks in geophysical inversion, structural design, statistical estimation, and circuit sizing routinely reduce to numerical optimization. Over seven decades, applied mathematics, control, operations research, and machine learning have produced a wide range of solvers~\cite{hestenes1952cg,nocedal2006numerical,nesterov1983method,barzilai1988bb,polyak1964hb,odonoghue2015restart,beck2009fista,eckstein1992dr,boyd2011admm,chambolle2011pdhg,bauschke2017convex,nemirovski1983complexity,kingma2015adam,hansen2001cmaes}. Curvature methods precondition narrow valleys, splitting schemes alternate projections across constraints and nonsmooth terms, and derivative-free methods shrink sampling distributions or fit local surrogates. Despite their different notations, these solvers reuse a small set of core operations: curvature scaling, projection onto feasible sets, rank-based sample reweighting, and nested inner-outer loops.

In automated discovery of physical laws, dimensional analysis and symmetry constraints allow computers to extract compact algebraic equations directly from experimental measurements~\cite{schmidt2009distilling,udrescu2020aifeynman}. Extending that idea to iterative optimization algorithms has proved harder. Modular frameworks tune or recombine blocks from a hand-coded library~\cite{hutter2019automl,zhao2024autooptlib}. That design keeps candidate solvers stable, but confines the search to the library's preset state representation: if every module stores only a point vector, no recombination can introduce an inverse-Hessian matrix or a dual multiplier. Unconstrained symbolic search and code-evolution methods~\cite{chen2023lion,chen2024symbol,romera2024funsearch,fawzi2022alphatensor} avoid fixed libraries, yet most randomly assembled expressions violate dimensional consistency, and algebraically equivalent forms proliferate until finite evaluation budgets are exhausted.

Two algebraic properties of optimization operators have received much less attention in automated search. First, operator simplification is conditional. Projecting a scalar onto a closed interval is idempotent, but soft-thresholding shrinkage is not: applying it twice removes $2\lambda$ rather than $\lambda$ from each surviving component. Treating both with an unconditional idempotence rule silently corrupts candidate updates. Second, algorithmic transformations rarely commute. If a noisy gradient is scaled by local curvature and then clipped, the trajectory differs from clipping first and scaling second; at identical parameter values, one order converges and the other diverges.

Here we combine typed operator representation, premise-checked rewriting, template-free search, and equivariant compilation into a single workflow. We formulate a typed operator algebra, $\lambda_{\mathrm{opt}}$, that tracks state spaces and physical units and explains why existing automated methods cannot reach certain algorithm classes. We attach finite premise checks to equivalence graphs and prove that non-commuting transformations require representing algorithms as ordered derivation paths rather than unordered attribute maps. Without classical templates, we generate type-valid formulas top-down and maintain structural diversity during evolution, separating continuous constants from exact integers. This search finds a self-regularized rank-one curvature update and partitions algorithm constants into three sensitivity classes. Guided by a quotient-space generalization bound, we then compile symmetry-preserving operators into matrix-free solvers for large continuum problems and build a rank-based adaptive solver for black-box multi-constraint design.

\section*{Results}

\subsection*{Typed operator algebra and physical dimensional laws}

Any iterative optimizer is a state transition $(X_{k+1}, m_{k+1}) = \mathcal{A}(X_k, m_k)$ that updates a decision state $X_k$ and internal memory $m_k$, such as a velocity vector in momentum schemes or an inverse-curvature matrix in quasi-Newton methods. Free symbolic search breaks down because valid optimization updates obey geometric and dimensional constraints that untyped grammars ignore. In $\lambda_{\mathrm{opt}}$, every valid term carries a static tag $\tau = (\mathcal{S}, (d_X, d_F), \pi)$ specifying its geometric state space $\mathcal{S}$, its physical dimensional exponents $(d_X, d_F)$, and a premise record $\pi$ for convexity, symmetry, and variable scope (Materials and Methods, M1).

\begin{figure*}[tp]
\centering
\includegraphics[width=0.90\textwidth,height=0.73\textheight,keepaspectratio]{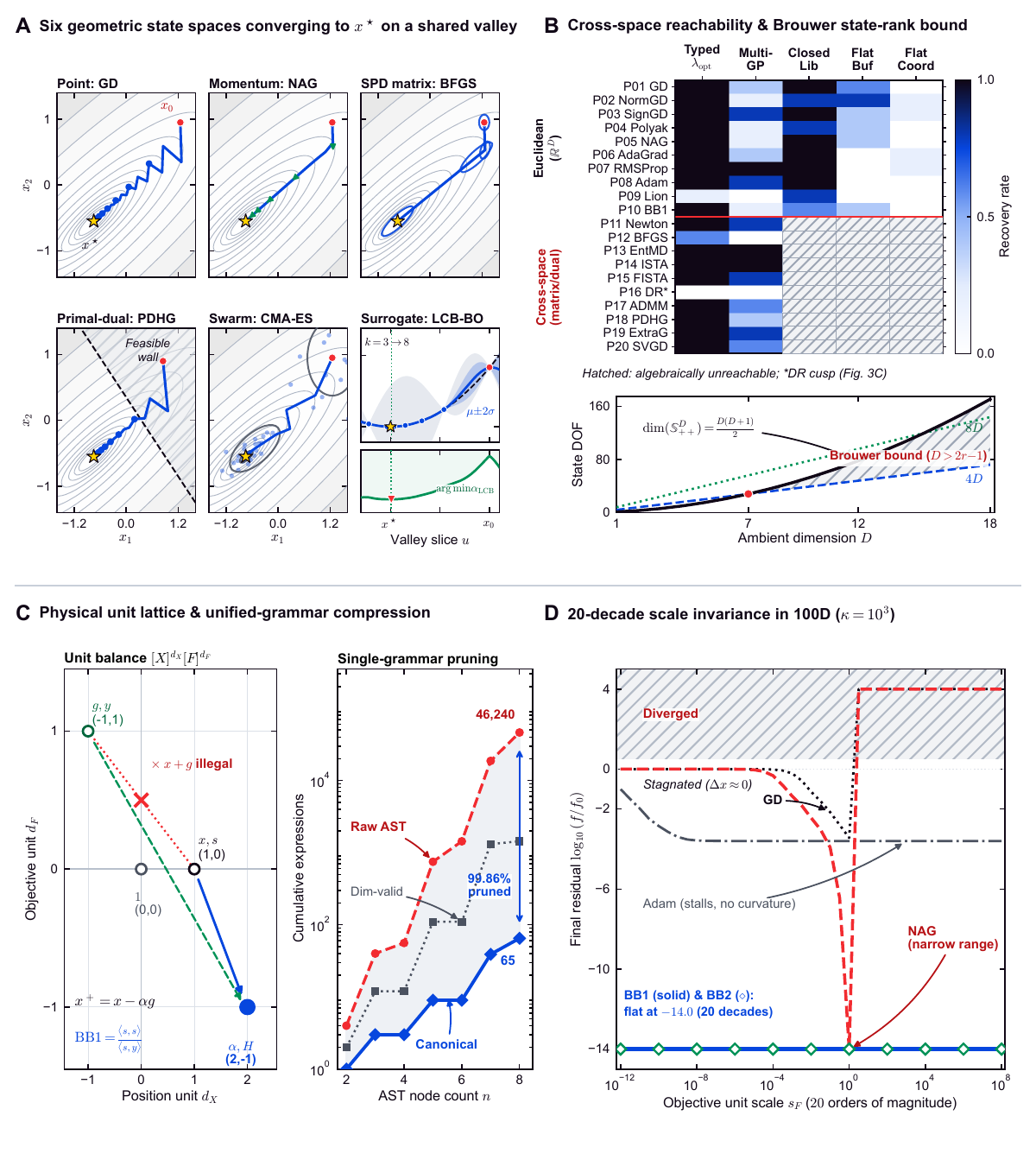}
\caption{\textbf{Typed operator algebra, cross-space reachability, and dimensional invariance.}
(\textit{A}) Six geometric state spaces converging to $x^\star$ (gold star) on a shared oblique valley: GD, NAG, BFGS, PDHG, CMA-ES, and LCB-BO along the principal valley slice (posterior $\mu \pm 2\sigma$ shrinks from $k = 3$ gray to $k = 8$ blue; lower strip marks $\arg\min \alpha_{\mathrm{LCB}}$). Red dots mark $x_0$.
(\textit{B}) Top: recovery rates across 20 template-free tasks (10 Euclidean above the red line, 10 cross-space below) for five search methods; hatched cells are algebraically unreachable (asterisk marks the Douglas--Rachford cusp in Fig.~\ref{fig:discovery}C). Bottom: degrees of freedom of $\mathbb{S}_{++}^D$ versus an $rD$ vector cache; the shaded region marks the Brouwer bound for $D > 2r - 1$.
(\textit{C}) Left: unit lattice $[X]^{d_X}[F]^{d_F}$, where $x + g$ is rejected statically and valid step sizes and inverse Hessians have exponent $(2, -1)$. Right: cumulative expressions up to eight nodes under a single grammar; static rules cut 46,240 raw trees to 65 canonical candidates (99.86\% pruned) before evaluation.
(\textit{D}) Terminal $\log_{10}(f/f_0)$ on a 100D rotated quadratic ($\kappa = 10^3$) across 20 decades of objective scale $s_F$: BB1 (blue) and BB2 (green diamonds) stay at $-14.0$, GD and NAG succeed only near $s_F \approx 1$, and Adam stalls.}
\label{fig:atlas}
\end{figure*}

Dimensional balance appears already in a single gradient step, $x^+ = x - \alpha g$. Assign decision variables $x \in \mathbb{R}^D$ a position unit $[X]$ and objective values $f(x)$ an energy or cost unit $[F]$; the gradient $g = \nabla f(x)$ then has unit $[F]/[X]$. Indexing each quantity by its exponent pair $(d_X, d_F)$ in $[X]^{d_X}[F]^{d_F}$ assigns $(1, 0)$ to the displacement $s = x^+ - x$ and $(-1, 1)$ to the gradient difference $y = g^+ - g$. Just as a physical equation cannot add length to force, the bare sum $x + g$ is rejected at construction time. For a scalar step $x^+ = x - \alpha g$ or matrix step $x^+ = x - H g$ to balance units, both the step size $\alpha$ and the inverse-curvature matrix $H$ must have exponent pair $(2, -1)$ (Fig.~\ref{fig:atlas}C, Left). In the classical Barzilai--Borwein step $\mathrm{BB1} = \langle s, s\rangle / \langle s, y\rangle$, the numerator has unit $(2, 0)$ and the denominator has unit $(0, 1)$, so the quotient has unit $(2, -1)$.

The geometric state space $\mathcal{S}$ determines which mechanisms an algorithm can represent. Our algebra spans six state spaces. Three handle continuous geometry and local curvature: Euclidean point and momentum spaces ($\mathbb{R}^D$ and $\mathbb{R}^{2D}$), the symmetric positive-definite inverse-curvature manifold ($\mathbb{R}^D \times \mathbb{S}_{++}^D$), and primal-dual product spaces ($\mathbb{R}^D \times \mathbb{R}^m$). Three handle probabilistic sampling and black-box models: measure-valued distributions updated by covariance adaptation as in covariance matrix adaptation evolution strategy (CMA-ES), finite interacting particle swarms, and surrogate models with region search trees exemplified by Gaussian-process lower confidence bound Bayesian optimization (LCB-BO). Together these six spaces represent 30 classical algorithms across disciplines (Appendix, Section S1 and Table S1). Figure~\ref{fig:atlas}A separates point and momentum trajectories to display six representative classes converging to the unique minimizer $x^\star$ of a shared oblique valley. Point gradient descent zigzags along steep walls, momentum cuts along the valley floor, Broyden--Fletcher--Goldfarb--Shanno (BFGS) aligns inverse-curvature ellipses to the quadratic contours, and primal-dual hybrid gradient (PDHG) tracks the linear boundary. Among probabilistic methods, CMA-ES contracts its sampling covariance onto $x^\star$, and LCB-BO shrinks its posterior uncertainty band along the principal slice as it queries the minimum of its acquisition function.

Grouping algorithms by state space reveals two structural limits of existing search methods (Appendix, Propositions S2--S4). Closed modular libraries remain confined to a single state space, so recombination cannot introduce a new state space. A flat cache of $r$ history vectors carries $rD$ scalar coordinates, far fewer than the $D(D+1)/2$ independent entries of $\mathbb{S}_{++}^D$. Whenever $D > 2r - 1$, Brouwer's invariance of domain rules out any continuous injective embedding of $\mathbb{S}_{++}^D$ into an $rD$-dimensional vector buffer (Fig.~\ref{fig:atlas}B, Bottom). On a 20-task template-free suite split evenly between Euclidean point tasks and cross-space tasks, closed single-space libraries, flat vector buffers, and coordinatewise symbolic search fail on all 10 cross-space tasks. Unpruned multi-space genetic programming (Multi-GP) can enter those spaces, but combinatorial blowup degrades recovery. Typed $\lambda_{\mathrm{opt}}$ reaches all six spaces and recovers every target except one two-proximal splitting task tied to an exact integer constant (Fig.~\ref{fig:atlas}B, Top; Appendix, Table S5).

Once a state space is fixed, dimensional balance and rotational symmetry compress the search space before any numerical test runs. By the Buckingham $\Pi$ theorem and Weyl's invariant theory~\cite{buckingham1914pi,weyl1939classical}, any smooth, rotationally equivariant, dimensionally balanced displacement formed from $k$ input vectors $v_1, \dots, v_k$ (such as $s$, $g$, and $y$) has the form
\begin{equation}
\Delta x \;=\; \sum_{i=1}^{k} \alpha_i\,\phi_i\!\left(\Pi_1, \dots, \Pi_m\right) v_i.
\label{eq:weyl}
\end{equation}
Here $\alpha_i$ converts $v_i$ to position unit $[X]$ (for example, $\alpha_s = 1$ and $\alpha_g = \langle s, s\rangle / \langle s, y\rangle$), and each dimensionless coefficient $\phi_i$ depends only on dimensionless inner-product ratios $\Pi_1, \dots, \Pi_m$ such as $\langle s, g\rangle^2 / (\langle s, s\rangle \langle g, g\rangle)$. The number of independent invariants depends on $k$ alone and not on the ambient dimension $D$ (Appendix, Proposition S1). When expressions are built as syntax trees over a fixed set of leaves and arithmetic primitives, dimensional balance, translation invariance, and commutative deduplication cut 46,240 raw trees of up to eight nodes down to 65 canonical candidates (a 99.86\% reduction) prior to evaluation (Fig.~\ref{fig:atlas}C, Right; Materials and Methods, M1).

Throughout this paper we measure accuracy by the logarithmic relative residual $\log_{10}((f - f^\star)/(f_0 - f^\star))$, written $\log_{10}(f/f_0)$ when $f^\star = 0$, where more negative values indicate higher precision. On a 100-dimensional rotated ill-conditioned quadratic ($\kappa = 10^3$), we swept the objective unit scale $s_F$ across 20 orders of magnitude. Dimensionally balanced curvature steps BB1 and $\mathrm{BB2} = \langle s, y\rangle / \langle y, y\rangle$ stay flat at machine precision ($-14.0$) across the entire 20-decade range. Fixed-step gradient descent (GD) and Nesterov accelerated gradient (NAG) converge only in a narrow band near $s_F \approx 1$: they stagnate at small scales and diverge at large scales. Without curvature scaling, coordinatewise Adam plateaus at high error and fails in the small-scale limit (Fig.~\ref{fig:atlas}D).

\subsection*{Guarded algebraic rewriting and non-commuting construction order}

Unlike elementary algebra in symbolic regression, optimization identities hold only under explicit premises: clamping onto $[0, 1]$ is idempotent, soft-thresholding is not, and the variational duality equating exponential tilting of a probability measure to a Kullback--Leibler proximal step holds only when the potential does not depend on the target distribution (Appendix, Section S1, Axioms A1--A8). To guard against unsound merges, each equivalence class in our equivalence graph carries four static attributes recording domain regularity, operator kind, state write isolation, and variable scope. Each slot has four ordered levels and advances monotonically without reversing, allowing at most three transitions per slot (12 across all four). Saturation therefore terminates in finitely many passes without numerical testing and admits only premise-verified merges (Materials and Methods, M2).

Composition order is equally consequential. Problem attributes can be listed in any order: an ill-conditioned derivative-free objective is the same problem as a derivative-free ill-conditioned objective. Yet when the corresponding algorithmic transformations $\mathcal{F}_i$ are composed onto a base scheme $\mathcal{A}_0$ to form $\mathcal{F}_{i_L} \circ \dots \circ \mathcal{F}_{i_1}(\mathcal{A}_0)$, standard transformations fail to commute even at identical parameter values (Appendix, Proposition S5). Problem properties commute, but operator transformations do not ($AB \neq BA$). Consequently, no strict functor can map unordered sets of problem attributes to canonical algorithms while preserving composition (Theorems 1a and 1b; Appendix, Sections S2 and S5). Algorithms must instead be indexed by ordered derivation paths in the free path category $\mathbf{Path}(\mathcal{G}_{\mathrm{prob}})$, where distinct orderings correspond to distinct dynamical systems.

\begin{figure*}[tp]
\centering
\includegraphics[width=0.90\textwidth,height=0.72\textheight,keepaspectratio]{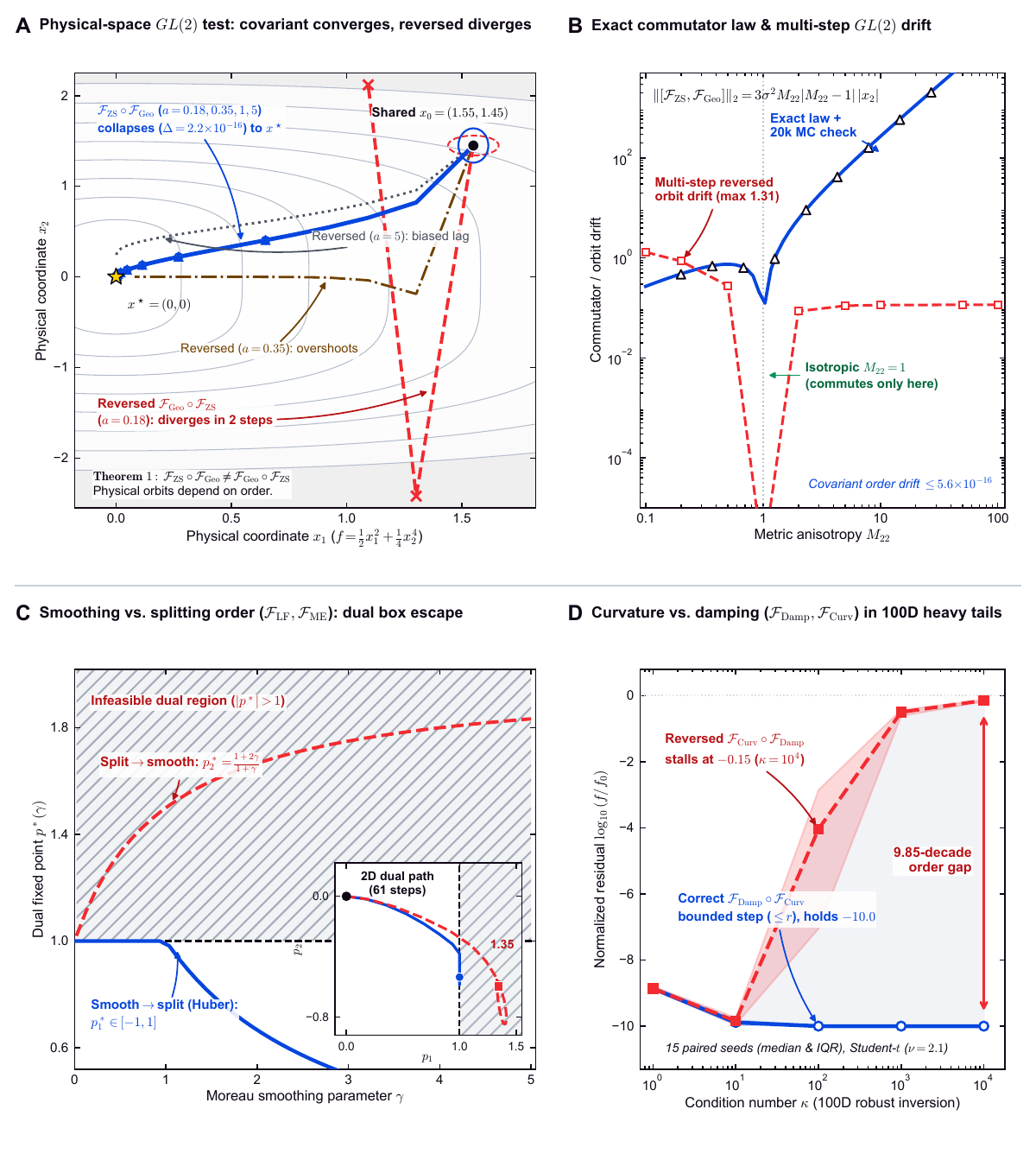}
\caption{\textbf{Same-parameter operator order determines stability and separates residuals by nearly ten orders of magnitude in 100D noisy inversion.}
(\textit{A}) Trajectories on $f(x_1, x_2) = \frac{1}{2}x_1^2 + \frac{1}{4}x_2^4$ run in stretched coordinates ($a = 0.18, 0.35, 1, 5$) and mapped back to physical coordinates. Metric-first covariant smoothing ($\mathcal{F}_{\mathrm{ZS}} \circ \mathcal{F}_{\mathrm{Geo}}$, blue) collapses all stretch ratios to machine precision ($\Delta = 2.2 \times 10^{-16}$) onto $x^\star$; reversed order ($\mathcal{F}_{\mathrm{Geo}} \circ \mathcal{F}_{\mathrm{ZS}}$) diverges in two steps at $a = 0.18$ (dashed red) and overshoots or lags otherwise.
(\textit{B}) Across anisotropy $M_{22} \in [0.1, 100]$, Eq.~(\ref{eq:commutator}) (blue) matches 20,000-sample Monte Carlo checks (triangles) and vanishes only at $M_{22} = 1$; dashed red shows reversed multi-step drift (max 1.31), and covariant drift stays below $5.6 \times 10^{-16}$.
(\textit{C}) Dual fixed point versus Moreau parameter $\gamma$: smoothing before splitting stays inside $[-1, 1]$ (blue); splitting before smoothing follows $(1 + 2\gamma)/(1 + \gamma)$ outside $[-1, 1]$ (red). Inset: 61-step 2D dual paths.
(\textit{D}) 100D heavy-tailed Student-$t$ inversion (15 paired seeds; medians and interquartile bands) versus $\kappa$. Curvature-then-damping (blue) holds $-8.86$ to $-10.00$; reversed order (red) stalls at $-0.15$ at $\kappa = 10^4$.}
\label{fig:noncomm}
\end{figure*}

Three same-parameter physical tests illustrate the dynamical cost of reversing order. First, compare derivative-free Gaussian smoothing $\mathcal{F}_{\mathrm{ZS}}$ at radius $\sigma$ with anisotropic metric rescaling $\mathcal{F}_{\mathrm{Geo}}$ by $\mathbf{M} = \mathrm{diag}(1, M_{22})$ on the two-dimensional quartic potential $f(x_1, x_2) = \frac{1}{2}x_1^2 + \frac{1}{4}x_2^4$. Gaussian smoothing along the non-quadratic coordinate introduces a bias term $3\sigma^2 x_2$. Suppose observers run the same step size in stretched coordinates $\tilde{x} = \mathrm{diag}(1, a)\,x$, where the transformed metric has entry $\widetilde{M}_{22} = a^2$, and map every trajectory back to shared physical coordinates $x$. When metric transformation precedes covariant smoothing ($\mathcal{F}_{\mathrm{ZS}} \circ \mathcal{F}_{\mathrm{Geo}}$), the perturbation ellipsoid deforms with the coordinates; the update is strictly $GL(2)$-equivariant, and trajectories for all stretch factors $a$ collapse onto a single curve converging to the origin. In the reverse order ($\mathcal{F}_{\mathrm{Geo}} \circ \mathcal{F}_{\mathrm{ZS}}$), smoothing acts on an isotropic ball before multiplication by $\mathbf{M}$, which produces a nonzero commutator in the second coordinate:
\begin{equation}
[\mathcal{F}_{\mathrm{ZS}}(\sigma),\, \mathcal{F}_{\mathrm{Geo}}(\mathbf{M})]_2(x) \;=\; 3\sigma^2 M_{22}(M_{22} - 1) x_2.
\label{eq:commutator}
\end{equation}
This reversed order breaks equivariance and amplifies smoothing bias in physical space by $a^{-2}$. Under strong compression ($a = 0.18$), the trajectory exits the domain in two steps; at milder stretch factors, trajectories overshoot or lag (Fig.~\ref{fig:noncomm}A). Across three decades of metric anisotropy $M_{22}$, Eq.~(\ref{eq:commutator}) matches 20,000-sample Monte Carlo estimates and vanishes only at $M_{22} = 1$ (Fig.~\ref{fig:noncomm}B).

Second, consider the nonsmooth composite problem $\min_x \frac{1}{2}(x - 2)^2 + |x|$ under Moreau envelope smoothing $\mathcal{F}_{\mathrm{ME}}$ with parameter $\gamma > 0$~\cite{nesterov2005smooth} and Legendre--Fenchel dual splitting $\mathcal{F}_{\mathrm{LF}}$. In the dual formulation $|x| = \max_{|p| \le 1} p x$, the multiplier $p$ acts as a bounded force in $[-1, 1]$. If $|x|$ is smoothed before dual splitting, the primal slope stays in $[-1, 1]$ and the dual fixed point $p_1^*(\gamma)$ remains feasible for all $\gamma > 0$. In the reverse order, splitting first and then applying Moreau smoothing with the same $\gamma$ to the dual box indicator yields the unique equilibrium $p_2^*(\gamma) = (1 + 2\gamma)/(1 + \gamma) > 1$, which violates the dual constraint for every $\gamma > 0$ (Fig.~\ref{fig:noncomm}C).

Third, consider high-dimensional ill-conditioned regression corrupted by heavy-tailed Student-$t$ gradient outliers, where an optimizer combines inverse-curvature preconditioning $\mathcal{F}_{\mathrm{Curv}}$ with radial step damping $\mathcal{F}_{\mathrm{Damp}}$ at safety cap $r_{\mathrm{cap}}$. When curvature preconditioning precedes damping ($\mathcal{F}_{\mathrm{Damp}} \circ \mathcal{F}_{\mathrm{Curv}}$), every step has norm below $r_{\mathrm{cap}}$ regardless of the condition number $\kappa$. In the reverse order ($\mathcal{F}_{\mathrm{Curv}} \circ \mathcal{F}_{\mathrm{Damp}}$), raw gradients are clipped before multiplication by the ill-conditioned inverse Hessian, causing a minimax trade-off: a large clip radius lets outliers along flat directions grow by a factor of $\kappa$ after preconditioning, but a small radius attenuates valid gradients along steep directions by $1/\kappa$. No choice of scalar clip radius avoids an $\Omega(\sqrt{\kappa})$ distortion barrier. On 100-dimensional heavy-tailed regression, $\mathcal{F}_{\mathrm{Damp}} \circ \mathcal{F}_{\mathrm{Curv}}$ reaches $-10.0$ across all tested $\kappa$. Swapping the two steps leaves the residual at $-0.15$ when $\kappa = 10^4$, a 9.85-decade loss (Fig.~\ref{fig:noncomm}D).

\subsection*{Template-free typed search and autonomous discovery}

To test whether typed rules support template-free algorithm discovery, we paired a top-down generator with equivalence deduplication and quality-diversity evolution (Materials and Methods, M3). Rather than sampling arbitrary strings and discarding unit errors afterward, the generator expands expressions from the required output type. For a matrix update of unit $(2, -1)$ structured as an outer product over an inner product, the numerator accepts only displacement-unit vectors such as $s$ or $s - Hy$, and the denominator accepts only energy-unit scalars. Every generated candidate passes static dimensional, symmetry, and scope checks before entering the guarded equivalence graph, so mathematically identical trees are evaluated at most once. Valid candidates enter a two-dimensional archive indexed by node count and structural skeleton; retaining only the lowest-error expression in each cell maintains structural diversity and avoids collapse onto gradient descent. Continuous constants undergo real perturbations, and topological weights are searched over $\mathbb{Z}$.

\begin{figure*}[tp]
\centering
\includegraphics[width=0.90\textwidth,height=0.70\textheight,keepaspectratio]{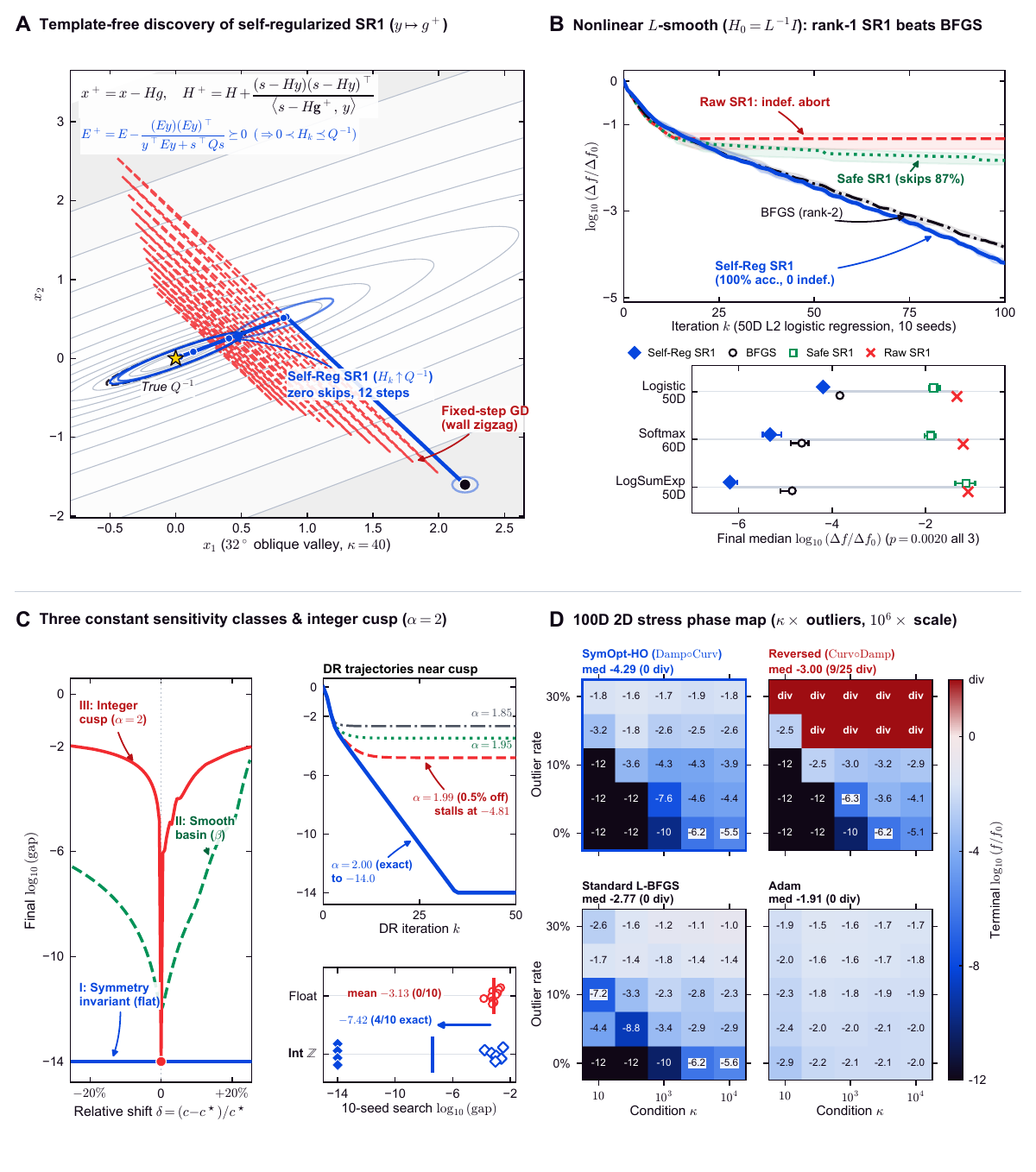}
\caption{\textbf{Template-free discovery of self-regularized SR1, three constant sensitivity classes, and 100D stress phase maps.}
(\textit{A}) Geometry on a $32^\circ$ oblique quadratic valley ($\kappa = 40$). Fixed-step GD oscillates across the walls (dashed red); discovered self-regularized SR1 (Eqs.~(\ref{eq:regsr1}) and (\ref{eq:loewner})) reaches $2.65 \times 10^{-16}$ in 12 steps (solid blue) as its inverse-curvature ellipses approach $Q^{-1}$ (dashed black) monotonically with no skipped steps.
(\textit{B}) Three 50D--60D $L$-smooth nonlinear convex benchmarks ($H_0 = L^{-1} I$, Armijo backtracking, 10 paired seeds). Top: 50D $\ell_2$ logistic medians and interquartile bands; rank-one self-regularized SR1 (blue, 100\% accepted, 0 indefinite) outperforms unscaled rank-two BFGS (black); safe SR1 skips 87\% of steps (green), and raw SR1 aborts (red). Bottom: terminal medians across all three tasks ($p = 0.0020$).
(\textit{C}) Constant sensitivity classes. Left: Class I flat invariants (blue), Class II smooth basins (green), and Class III integer cusps (red, $\alpha = 2$). Top right: Douglas--Rachford trajectories; exact $\alpha = 2.00$ drops to $-14.0$, and $\alpha = 1.99$ plateaus at $-4.81$. Bottom right: 10-seed search comparison showing integer-ring search ($\mathbb{Z}$) lowers mean error from $-3.13$ (0/10) to $-7.42$ (4/10 exact).
(\textit{D}) 100D stress maps under $10^6\times$ objective rescaling across $\kappa$ and outlier rate. SymOpt-HO (blue frame) has no divergences and best median ($-4.29$); reversed order diverges on 9/25 cells (``div'').}
\label{fig:discovery}
\end{figure*}

The principal discovery came from template-free search in the matrix state space $\mathbb{R}^D \times \mathbb{S}_{++}^D$. Quasi-Newton methods approximate the inverse Hessian with a symmetric matrix $H$ using the secant relation $H^+ y \approx s$. Given only the variables $x, g, s, y, H$ and no classical update templates, neither untyped random search nor post-hoc unit-filtered search improved noticeably over plain gradient descent under equal evaluation budgets. With static typing and guarded deduplication, all 10 independent runs reached machine precision (paired Wilcoxon $p = 0.0020$; Appendix, Table S2) and recovered a self-regularized rank-one secant update not present in standard quasi-Newton schemes (Fig.~\ref{fig:discovery}A):
\begin{equation}
x^+ \;=\; x - H g,
\qquad
H^+ \;=\; H + \frac{(s - H y)(s - H y)^\top}{\langle s - H g^+,\, y\rangle}.
\label{eq:regsr1}
\end{equation}

Classical symmetric rank-one (SR1) updating shares the same numerator as Eq.~(\ref{eq:regsr1}) but divides by $\langle s - Hy, y\rangle$, which can vanish or turn negative and destroy positive definiteness. Standard safe SR1 therefore relies on skipping thresholds that discard most curvature updates, or practitioners switch to the costlier rank-two BFGS update~\cite{nocedal2006numerical}. Substituting the updated gradient $g^+$ for $y$ inside $s - Hy$ removes this breakdown on convex quadratics and widens the safe operating region on smooth nonlinear objectives. On any positive-definite quadratic $f(x) = \frac{1}{2}x^\top Q x + b^\top x$ ($Q \succ 0$) initialized conservatively with $0 \prec H_0 \preceq Q^{-1}$, let $E_k = Q^{-1} - H_k$. Since $s_k = -H_k g_k$, $g_{k+1} = g_k + y_k$, and $y_k = Q s_k$, direct substitution gives $s_k - H_k y_k = E_k y_k$ and $s_k - H_k g_{k+1} = E_k y_k + s_k$. The new denominator splits into a nonnegative term plus a strictly positive energy term:
\begin{equation}
\langle s_k - H_k g_{k+1},\, y_k\rangle \;=\; y_k^\top E_k y_k + s_k^\top Q s_k \;>\; 0.
\label{eq:denom}
\end{equation}
By the Schur complement of a $2 \times 2$ positive semidefinite block matrix (Appendix, Section S2), the next error matrix satisfies
\begin{equation}
E_{k+1} \;=\; E_k - \frac{(E_k y_k)(E_k y_k)^\top}{y_k^\top E_k y_k + s_k^\top Q s_k} \;\succeq\; 0.
\label{eq:loewner}
\end{equation}
With no skipping thresholds, Eq.~(\ref{eq:regsr1}) preserves exact $GL(D)$ affine invariance and enforces monotone Loewner bracketing $0 \prec H_0 \preceq H_k \preceq H_{k+1} \preceq Q^{-1}$ (Fig.~\ref{fig:discovery}A). Set $\kappa_0 = \|(Q^{1/2} H_0 Q^{1/2})^{-1}\|_2$. Applying the matrix determinant lemma and the arithmetic--geometric mean inequality (Appendix, Section S2) gives the finite-step convergence bound
\begin{equation}
\frac{f(x_N) - f^\star}{f(x_0) - f^\star} \;\le\; \left(\frac{2.5\,\kappa_0 D \ln \kappa_0}{N}\right)^N.
\label{eq:qsuper}
\end{equation}
Once $N$ exceeds $2.5\,\kappa_0 D \ln \kappa_0$, the per-step contraction factor shrinks toward zero. This establishes finite-step Q-superlinear convergence at the same scaling order as greedy quasi-Newton schemes~\cite{rodomanov2021greedy}, without Hessian-vector products or rank-two updates. The added $s^\top Q s$ regularization term trades exact $D$-step quadratic termination for parameter-free positive definiteness.

On general smooth nonlinear convex functions satisfying $\nabla^2 f(x) \preceq L I$, monotone bracketing does not hold unconditionally because the secant-averaged Hessian $\bar{Q}_k = \int_0^1 \nabla^2 f(x_k + t s_k)\,\mathrm{d}t$ varies along the trajectory; entering a steeper region from a flat tail can push $H_k$ above $\bar{Q}_k^{-1}$ (Appendix, Section S2 gives a one-dimensional $C^\infty$ strongly convex counterexample). Even so, paired with an Armijo backtracking step $\alpha_k \in (0, 1]$, the denominator equals $(1 + \alpha_k^{-1}) s_k^\top y_k - y_k^\top H_k y_k$ and provides two parameter-free algebraic safeguards. First, positivity requires only $y_k^\top H_k y_k / (s_k^\top y_k) < 1 + \alpha_k^{-1} \ge 2$, more than doubling the classical SR1 threshold of 1. Second, whenever $y_k^\top H_k y_k \le s_k^\top y_k$, the updated secant response $H_{k+1} y_k$ is a damped convex combination of $H_k y_k$ and $s_k$, which prevents the large overshoot seen near the singular denominator of classical SR1.

We tested this behavior on three 50- to 60-dimensional smooth nonlinear convex benchmarks ($\ell_2$-regularized logistic regression, four-class softmax classification, and smooth log-sum-exp minimization), all initialized at $H_0 = L^{-1} I$ with Armijo backtracking (Fig.~\ref{fig:discovery}B). Raw SR1 aborted on every run after losing positive definiteness, and safe SR1 skipped 87--94\% of updates. Self-regularized SR1 accepted 100\% of updates with no indefinite steps and outperformed unscaled rank-two BFGS on all three problems ($p = 0.0020$ on each). When BFGS is instead augmented with Nocedal--Wright first-step rescaling $(s_0^\top y_0 / y_0^\top y_0) I$, rank-two BFGS regains a faster asymptotic rate (Appendix, Table S3). On a 50-dimensional quartic Laplacian energy with unbounded curvature, negative denominators reappeared as expected once global $L$-smoothness no longer held.

A second pattern emerged in two-proximal splitting tasks: algorithm constants fall into three sensitivity classes under relative perturbation $\delta = (c - c^\star)/c^\star$ (Fig.~\ref{fig:discovery}C, Left). Flat scale invariants (Class I), such as an overall multiplier on BB1, have no effect on convergence. Smoothly varying parameters (Class II), like heavy-ball momentum $\beta$, sit in broad basins amenable to continuous tuning. By contrast, topological weights (Class III), such as the reflection coefficient $\alpha$ in Douglas--Rachford splitting ($\alpha P - I$), exhibit a sharp cusp at an exact integer. Fixed-point cancellation requires $\alpha = 2$. A 0.5\% error ($\alpha = 1.99$) plateaus at $-4.81$ within 20 iterations, whereas $\alpha = 2.00$ drops linearly to $-14.0$ (Fig.~\ref{fig:discovery}C, Top Right). Continuous floating-point search cannot cross this residual floor, averaging $-3.13$ over 10 seeds (0/10 exact). Restricting the reflection weight to $\mathbb{Z}$ recovers exact convergence on 4/10 runs and lowers the 10-seed mean to $-7.42$ (Fig.~\ref{fig:discovery}C, Bottom Right).

Finally, we allowed template-free search inside a nested bilevel space to choose both operator components and the composition order between inner limited-memory curvature scaling and outer step damping and restart (Materials and Methods, M3). Evaluated only on four 16-dimensional training tasks, the search selected the safe composition $\mathrm{Damp} \circ \mathrm{Curv}$. The resulting bilevel method (SymOpt-HO) combines six-step limited-memory secant directions with logarithmic radial damping scaled by the recent median step length and periodic gradient restart. Under a 100-dimensional stress grid combining a $10^6\times$ objective rescaling with condition numbers $\kappa \in [10, 10^4]$ and 0--30\% heavy-tailed impulse noise, SymOpt-HO is the only tested solver with no divergences and the lowest median residual ($-4.29$). Reversing its two stages to $\mathrm{Curv} \circ \mathrm{Damp}$ causes divergence in 9 of 25 grid cells; standard limited-memory BFGS (L-BFGS) and Adam also degrade markedly (Fig.~\ref{fig:discovery}D; Appendix, Tables S4 and S5).

\subsection*{Quotient-space generalization, symmetry-preserving compilation, and rank-based design}

Industrial solvers often fail when an engineer changes units, such as converting meters to millimeters or rescaling objectives and constraints by different powers of ten, because standard updates break the problem's symmetry group $G$ of coordinate, unit, and equality sign transformations (equality constraints can be negated, but inequalities must keep their sign). Identifying problems related by an element of $G$ defines the quotient space $\mathcal{P}/G$ of intrinsic problem instances. Let $\mathcal{A}$ belong to a finite hypothesis class with prefix code length $\mathrm{DL}(\mathcal{A})$, and let the bounded loss $L \in [0, 1]$ be strictly $G$-invariant. With probability at least $1 - \delta$ over $M$ independent training tasks drawn from $\mathbb{D}_{\mathrm{train}}$, the expected test loss on $\mathbb{D}_{\mathrm{test}}$ obeys a quotient-space generalization bound (Theorem 2; Appendix, Section S4):
\begin{equation}
\mathbb{E}_{\mathbb{D}_{\mathrm{test}}}[L(\mathcal{A})]
\;\le\;
\widehat{L}_M(\mathcal{A})
\;+\;
\underbrace{d_{\mathrm{TV}}\!\big((\pi_G)_\#\mathbb{D}_{\mathrm{test}},\, (\pi_G)_\#\mathbb{D}_{\mathrm{train}}\big)}_{\Delta_G}
\;+\;
\sqrt{\frac{\mathrm{DL}(\mathcal{A})\ln 2 + \ln(1/\delta)}{2M}}.
\label{eq:quotient}
\end{equation}
The first term is training error, the third is finite-sample variance controlled by description length and sample size $M$, and the middle term $\Delta_G$ is the total-variation distance between test and training distributions after the quotient map $\pi_G$ removes unit and coordinate differences. If test problems differ from training tasks only by units or coordinate changes, then $\Delta_G = 0$ and a symmetry-preserving solver incurs no orbit drift. When new geometries or coupled constraints enter ($\Delta_G > 0$), static invariance alone is insufficient and must be combined with online adaptation.

\begin{figure*}[tp]
\centering
\includegraphics[width=0.90\textwidth,height=0.68\textheight,keepaspectratio]{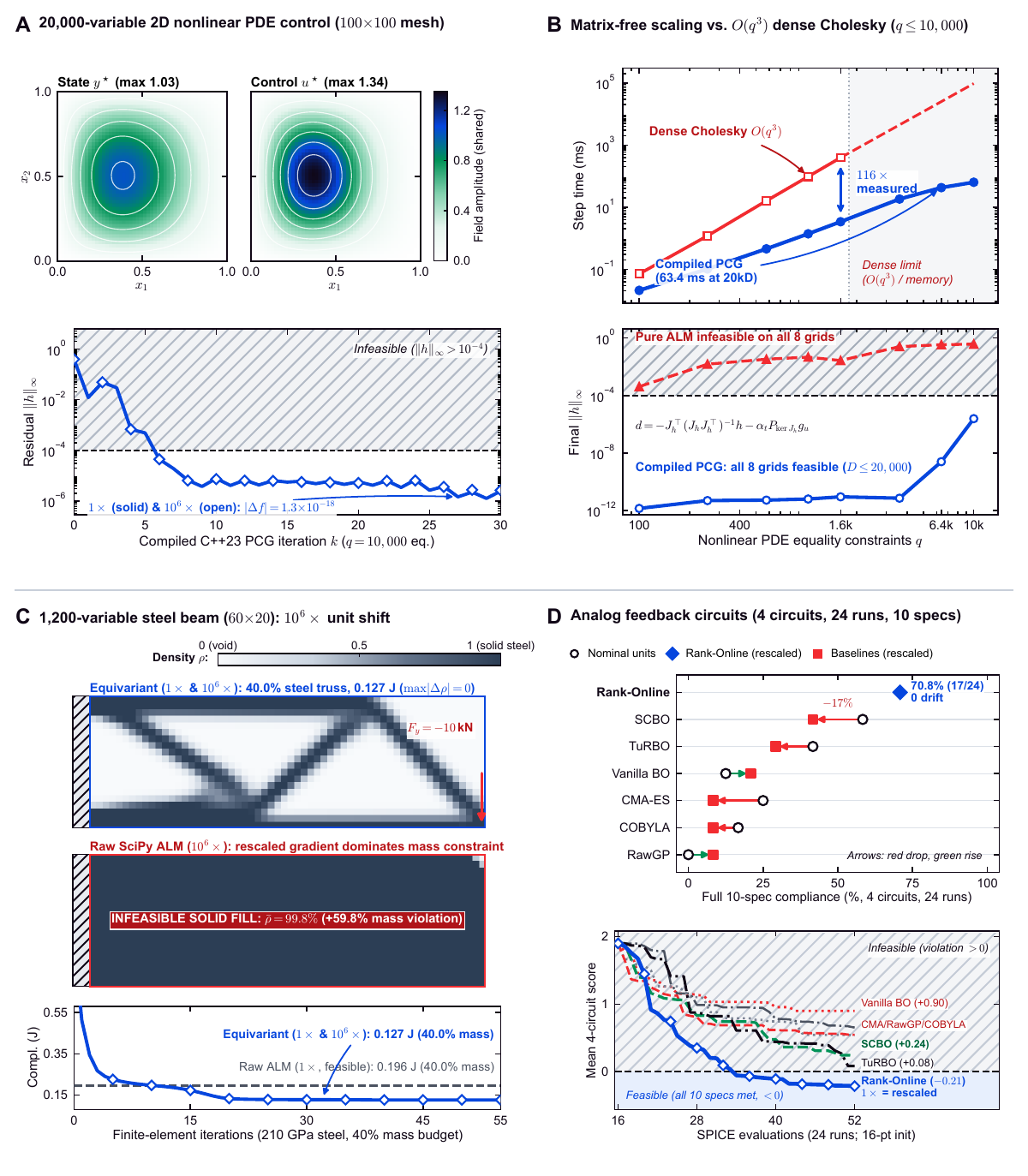}
\caption{\textbf{Symmetry-preserving compilation and rank-based adaptation on PDE control, structural topology, and analog circuit design.}
(\textit{A}) 2D nonlinear elliptic PDE optimal control (20,000 variables, 10,000 equalities, $100 \times 100$ mesh). Top: state $y^\star$ (peak 1.03) and stronger control forcing $u^\star$ (peak 1.34) on a shared scale $[0, 1.35]$. Bottom: nominal (blue) and $10^6\times$ rescaled (open diamonds) residuals coincide below the feasibility threshold ($|\Delta f| = 1.3 \times 10^{-18}$).
(\textit{B}) Mesh scaling ($q = 100$ to $10,000$). Top: compiled PCG (blue) runs $116\times$ faster than dense Cholesky (red) at $q = 1,600$ and takes 63.4 ms/step at $D = 20,000$. Bottom: Eq.~(\ref{eq:nullgn}) stays feasible on all eight meshes; pure augmented Lagrangian optimization fails on all eight.
(\textit{C}) 1,200-element steel cantilever (40.0\% mass budget; top scale maps density $\rho$ from 0 void to 1 solid steel). Top: identical 0.127 J truss under $1\times$ and $10^6\times$ scaling ($\max|\Delta\rho| = 0$). Middle: infeasible 99.8\%-solid fill from raw SciPy ALM at $10^6\times$. Bottom: compliance history versus nominal feasible baseline (0.196 J).
(\textit{D}) Analog feedback circuits (all 4 circuits, 24 runs, all 10 specifications). Top: nominal (open circles) versus rescaled (filled markers) full-compliance rates; Rank-Online holds 70.8\% (17/24) with no drift, and SCBO drops from 58.3\% to 41.7\%. Bottom: 52-evaluation SPICE trajectories plotted from the shared 16-point initialization through evaluation 52 (composite score $< 0$ feasible, $> 0$ violation). Under rescaling, Rank-Online ($-0.21$, identical to $1\times$) is the only solver entering the feasible region; all six baselines remain positive ($+0.08$ to $+0.90$).}
\label{fig:pde}
\end{figure*}

For large-scale continuous problems defined by explicit physical equations, $\min_x f(x)$ subject to $q$ nonlinear equalities $h(x) = 0$ with Jacobian $J_h = \nabla h$, we compile symmetry-preserving operators into standalone matrix-free C++23 solvers (Materials and Methods, M4). The solver receives no information about external scaling factors. At each step it normalizes the equality residual by the observable root-mean-square row norm $\sigma_J$ of the scaled Jacobian and normalizes the objective gradient to $g_u = g / \|g\|_2$, then splits the update into a normal feasibility restoration step and a tangential descent step (Fig.~\ref{fig:pde}B, Bottom):
\begin{equation}
d \;=\; -J_h^\top (J_h J_h^\top)^{-1} h \;-\; \alpha_t P_{\ker J_h} g_u.
\label{eq:nullgn}
\end{equation}
Negating any subset of equality constraints multiplies $h$ and $J_h$ by a diagonal sign matrix $S = \mathrm{diag}(\pm 1)$. Because $S^\top (S J_h J_h^\top S^\top)^{-1} S = (J_h J_h^\top)^{-1}$, the step $d$ automatically cancels both unit scaling and sign flips. The tangential step length $\alpha_t$ comes from a scaled second-order directional curvature ratio that eliminates objective units, and a physical-space trust region caps step size. Only sparse stencil-vector products are evaluated, so memory grows linearly with $q$.

We tested this compiled solver on two continuum physics problems. The first is two-dimensional nonlinear elliptic partial differential equation (PDE) optimal control discretized up to 20,000 decision variables and $q = 10,000$ nonlinear equality constraints (Fig.~\ref{fig:pde}A). On a shared amplitude scale, the optimal state $y^\star$ (peak 1.03) requires stronger positive control forcing $u^\star$ (peak 1.34) to balance Laplacian diffusion and cubic damping. Because the five-point stencil is sparse, dense Cholesky factorization requires $O(q^2)$ memory and $O(q^3)$ time. Our compiled matrix-free preconditioned conjugate gradient (PCG) solver is $116\times$ faster than dense Cholesky on the same machine at $q = 1,600$ and takes 63.4 ms per step at $D = 20,000$. It achieves feasibility on all eight meshes, while an augmented Lagrangian method with fixed penalties fails on every mesh (Fig.~\ref{fig:pde}B; Appendix, Section S4). At $D = 20,000$, neither $+10^6\times$ joint unit rescaling nor $-10^6\times$ equality sign inversion changes the physical objective by more than $1.3 \times 10^{-18}$ (Fig.~\ref{fig:pde}A, Bottom).

The second continuum benchmark is 1,200-element steel cantilever topology optimization minimizing structural compliance under a 40.0\% material mass cap. Under a $10^6\times$ compliance rescaling, the equivariant solver reproduces the exact 0.127 J diagonal truss element for element ($\max|\Delta\rho| = 0$). Under the same rescaling, standard SciPy bound-constrained L-BFGS (L-BFGS-B) augmented Lagrangian optimization is dominated by the rescaled objective gradient and converges to an infeasible 99.8\%-solid steel block (Fig.~\ref{fig:pde}C; Appendix, Section S4 reports 150 cross-unit runs across 10 engineering benchmarks).

For derivative-free multiphysics problems with strong topological shift ($\Delta_G > 0$), static invariance alone cannot track distorted feasible regions. We therefore constructed Rank-Online, a rank-based online adaptive solver invariant to the black-box group $G_{\mathrm{bb}}$ of strictly monotone objective transforms and independent positive constraint rescalings (Materials and Methods, M4). Design variables are scaled to $[0, 1]^D$ by box bounds, and each constraint is divided by the median of its positive initial samples to cancel arbitrary positive unit factors before surrogate fitting. Observed designs are ranked in three tiers: fully feasible designs first by objective, infeasible designs next by normalized total violation, and simulator failures last. Because objective values enter solely through rank, any monotone objective warp leaves every algorithmic decision unchanged. We map ranks among $t$ samples to normal quantiles $\Phi^{-1}((r_n - 0.5)/t)$ and compress heavy-tailed normalized constraints via $\mathrm{arsinh}$. Anisotropic Gaussian processes with automatic relevance determination are then fit to these dimensionless features and queried by maximizing expected improvement weighted by the joint probability of feasibility.

We tested Rank-Online on four analog feedback circuits with 21 to 38 coupled device parameters and 10 circuit specifications, using six seeds per circuit (24 paired runs) in a transistor-level SPICE simulator. Across all 10 specifications, Rank-Online shows no trajectory drift between nominal and rescaled units and achieves the highest full-compliance rate at 70.8\% (17/24). Under rescaling, BoTorch scalable constrained Bayesian optimization (SCBO) drops from 58.3\% to 41.7\%, and trust-region Bayesian optimization (TuRBO), CMA-ES, constrained optimization by linear approximation (COBYLA), Vanilla BO, and RawGP all fall below 30\% (Fig.~\ref{fig:pde}D, Top). Across all 52 total SPICE evaluations (16 shared initialization points plus 36 active optimization steps), we score each design so that negative values indicate full compliance with all 10 specifications and positive values measure constraint violation. Under unit rescaling, Rank-Online is the only method whose trajectory enters the feasible region (mean of per-circuit medians $-0.21$, matching its nominal curve); all six baselines stay positive, between $+0.08$ and $+0.90$ (Fig.~\ref{fig:pde}D, Bottom; per-circuit breakdowns in Appendix, Section S4).

\section*{Discussion}

Numerical optimizers obey explicit algebraic and geometric constraints: state-space typing, dimensional balance, premise-checked simplification, and non-commuting composition order. Encoding these constraints in a typed operator algebra allowed template-free search to find a rank-one curvature update with a finite-step superlinear bound and enabled direct compilation of equivariant solvers for large physical systems. Three technical gaps remain. First, language-model-guided operator search~\cite{romera2024funsearch} will need grammar rules that separate scale invariants, continuous parameters, and exact integers if it is to reach fixed-point cusps reliably. Second, our Lean 4 proofs~\cite{demoura2021lean4} assume exact real arithmetic and do not yet cover floating-point rounding; on the numerical side, finer PDE discretizations will require sparse direct or multigrid preconditioners inside the compiled inner loop. Third, symmetry priors must reflect problem structure: on layered neural networks, global orthogonal symmetry erases inter-layer weight scales and must be replaced by a layerwise orthogonal group $G_{\mathrm{layer}}$ (Appendix, Section S4). Tightening these algebraic, numerical, and formal boundaries will determine how far automated synthesis can extend across scientific computing.

\section*{Materials and Methods}

\subsection*{M1. Typed operator grammar $\lambda_{\mathrm{opt}}$ and exact enumeration}

Every operator term in $\lambda_{\mathrm{opt}}$ carries a static type $\tau = (\mathcal{S}, (d_X, d_F), \pi)$. The state space $\mathcal{S}$ covers six spaces: Euclidean point and momentum spaces, symmetric positive-definite inverse-curvature matrices, primal-dual spaces, Wasserstein probability measures, finite particle swarms, and surrogate models with region trees. Primitive operators comprise objective and gradient queries ($\mathsf{Obs}$), proximal and projection maps ($\mathsf{Prox}$), inner and outer products, metric maps, and exponential tilting ($\mathsf{Tilt}$); combinators comprise sequential composition ($\circ$), state-disjoint parallel composition ($\otimes$), conditionals, and bounded nested loops ($\mathrm{Tr}_K$). In the syntax tree of BB1, $s$ has type $(\mathbb{R}^D, (1, 0))$ and $g, y$ have type $(\mathbb{R}^D, (-1, 1))$. The inner products $\langle s, s\rangle$ and $\langle s, y\rangle$ receive scalar types $(2, 0)$ and $(0, 1)$, so their quotient $\alpha$ has type $(2, -1)$; multiplying $g$ by $\alpha$ recovers a displacement of type $(1, 0)$ that can be subtracted from $x$. Four static rules enforce unit balance: addition and subtraction require identical exponents; inner products and scalar multiplication add exponents; scalar division subtracts exponents; and matrix-vector multiplication checks input-output compatibility. For Fig.~\ref{fig:atlas}C (Right), bottom-up dynamic programming over leaves $\{x, s, g, y, 1\}$ and seven operations (squared norm, addition, subtraction, dot product, scalar multiplication and division, and scalar-vector multiplication) enumerates all tree splits $n_1 + n_2 + 1 = n$ for $n = 2$ to $8$, and then filters by target unit $(1, 0)$, translation invariance (excluding bare $x$), commutativity, and multiplicative identity.

\subsection*{M2. Guarded equivalence graphs and finite termination}

An equivalence graph (e-graph) stores equivalent formulas compactly by sharing subtrees across equivalence classes. To prevent unsound algebraic rewrites, each class maintains four static attributes with four ordered levels each: domain regularity (closed convex indicator, general convex, smooth, general), operator kind (projection, proximal, subgradient, general), state write isolation (pure arithmetic, read-only observation, disjoint writes, shared writes), and variable scope (independent of target measure, frozen constant, self-referential coupling, general). Rewrite rules fire only when their premises hold: Axiom A4 permits proximal idempotence $\mathsf{Prox} \circ \mathsf{Prox} = \mathsf{Prox}$ only on closed convex indicators; Axiom A3 equates exponential tilting with Kullback--Leibler proximal steps only without self-referential coupling; and Axiom A6 swaps parallel branches only under disjoint state writes. Because each attribute updates monotonically in one direction without backtracking (at most three transitions per slot, 12 across all four), total label updates over $|C|$ classes cannot exceed $12|C|$. Saturation therefore terminates in finitely many steps and yields a canonical normal form (Appendix, Section S1).

\subsection*{M3. Template-free typed search, quality-diversity evolution, and SymOpt-HO}

The search cycles through four stages without classical templates. Top-down generation expands syntax trees from the target output type to a fixed depth cap so that every child slot contains only type- and unit-compatible subexpressions. Static checks verify dimensional balance, rotational or affine symmetry, and scope rules before sending valid trees to the guarded e-graph to skip previously evaluated equivalents. Novel candidates are scored on training tasks by median logarithmic residual over a fixed iteration budget, with a large penalty for divergence or overflow. Survivors populate a two-dimensional archive indexed by node count and structural skeleton, which retains only the best expression in each cell. New candidates are generated by crossover and type-preserving subtree mutation; continuous constants receive real perturbations, and reflection weights or related topological coefficients are enumerated over $\mathbb{Z}$.

For bilevel discovery, inner limited-memory curvature updates are nested inside outer damping and restart logic, and composition order is treated as a search decision. On four 16-dimensional training tasks, the search selected SymOpt-HO: BB2 initial scaling, a six-step limited-memory secant direction $v_k$, logarithmic radial damping $d_k = r_k \ln(1 + \|v_k\|_2 / r_k)\,(v_k / \|v_k\|_2)$ using the recent median step length $r_k$, and a directional alignment check every four iterations that resets history whenever $\langle g_k, d_k\rangle \le 0$.

\subsection*{M4. Symmetry-preserving matrix-free compilation and Rank-Online}

For equality-constrained problems $\min_x f(x)$ subject to $h(x) = 0$, our compiler emits standalone C++23 code without access to external scaling factors. The compiled solver accesses only scaled gradients $g$, Hessian-vector products $(\nabla^2 f) v$, residuals $h$, sparse Jacobian products $J_h$ and $J_h^\top$, and normal-equation diagonals $\mathrm{diag}(J_h J_h^\top)$. Each step computes the root-mean-square row norm $\sigma_J = \sqrt{\frac{1}{q}\sum_i (J_h J_h^\top)_{ii}}$, sets $\tilde{h} = h / \sigma_J$, $\tilde{J}_h = J_h / \sigma_J$, and $g_u = g / \|g\|_2$, and solves two matrix-free normal systems via Jacobi-preconditioned conjugate gradient for right-hand sides $\tilde{h}$ and $\tilde{J}_h g_u$ to obtain $z_h$ and $z_g$. The normal step $d_n = -\tilde{J}_h^\top z_h$ and tangential step $d_t = -(g_u - \tilde{J}_h^\top z_g)$ cancel both positive scaling and diagonal sign flips $S = \mathrm{diag}(\pm 1)$ via $S^\top (S J_h J_h^\top S^\top)^{-1} S = (J_h J_h^\top)^{-1}$. The tangential step length is $\alpha_t = \max(0,\, -\langle g_u, d_t\rangle / (\langle d_t, (\nabla^2 f) d_t\rangle / \|g\|_2))$ (zero if the denominator is nonpositive), capped by a physical trust-region radius.

For derivative-free constrained problems, Rank-Online achieves exact $G_{\mathrm{bb}}$ invariance in three steps. Decision variables are normalized to $[0, 1]^D$ by design bounds, and each constraint $c_j$ is divided by the median of its positive values among valid initial samples to cancel independent positive unit scales. All $t$ observed designs are ranked lexicographically: feasible points by objective, infeasible points by normalized total violation, and failed simulations last. Ranks $r_n$ map to standard normal quantiles $z_n = \Phi^{-1}((r_n - 0.5)/t)$, and normalized constraints pass through $\mathrm{arsinh}$. Automatic-relevance-determination Gaussian processes fitted to these dimensionless features select the next point by maximizing $\mathrm{EI}(x)\prod_j \mathbb{P}(c_j(x) \le 0)$.

\subsection*{Experimental protocols, statistical tests, and formal verification}

The 20-decade scale test in Fig.~\ref{fig:atlas}D spans $s_F \in [10^{-12}, 10^8]$ on a 100-dimensional rotated quadratic ($\kappa = 10^3$); Fig.~\ref{fig:noncomm}D runs 15 paired seeds per condition number under 100-dimensional Student-$t$ noise ($\nu = 2.1$). The three 50- to 60-dimensional nonlinear convex benchmarks in Fig.~\ref{fig:discovery}B run 10 paired seeds each with $H_0 = L^{-1} I$ and Armijo backtracking; paired significance uses two-sided Wilcoxon signed-rank tests with Holm correction for multiple comparisons. PDE scaling runs in standalone \texttt{-O3} C++23 across eight meshes ($N = 10$ to $100$) with both $+10^6\times$ unit rescaling and $-10^6\times$ equality sign inversion verified at $D = 20,000$. Cantilever topology optimization uses $60 \times 20$ four-node plane-stress finite elements with sensitivity filtering and compares the equivariant update with SciPy L-BFGS-B augmented Lagrangian optimization. Analog feedback circuits are evaluated in Ngspice-45.2 using open-source 130 nm CMOS device models across four benchmark topologies, 10 specifications, and six seeds in both nominal and rescaled regimes (24 paired runs, 52 total evaluations per run including 16 shared initial points); composite scores take $-\ln(1 + 1/\max(J, 10^{-3})) \le 0$ when all 10 specifications are met and positive normalized total violation otherwise. Core operator axioms, the non-commuting path theorem, quotient-space generalization decomposition, and compilation equivariance were verified offline in Lean 4.29.1 with no \texttt{sorry} placeholders and no custom axioms (Appendix, Sections S1--S5 and Table S6).

\subsection*{Data, Materials, and Software Availability}

All simulation code, C++23 solvers, benchmark data, figure scripts, and Lean 4 formal proof modules are deposited as a self-contained reproducibility archive accompanying this work and will be made publicly accessible upon publication.

\section*{Acknowledgments}

This work was supported by the Shanghai Municipal Special Program for Basic Research on General AI Foundation Models under Grant No. 2025SHZDZX026D20.

\FloatBarrier

\clearpage
\appendix
\setcounter{section}{0}
\setcounter{table}{0}
\setcounter{figure}{0}
\setcounter{equation}{0}
\renewcommand{\thesection}{S\arabic{section}}
\renewcommand{\thetable}{S\arabic{table}}
\renewcommand{\thefigure}{S\arabic{figure}}
\renewcommand{\theequation}{S\arabic{equation}}
\renewcommand{\theHsection}{S\arabic{section}}
\renewcommand{\theHtable}{S\arabic{table}}
\renewcommand{\theHfigure}{S\arabic{figure}}
\renewcommand{\theHequation}{S\arabic{equation}}

\begin{flushleft}
{\Large\sffamily\bfseries Appendix: Supporting Information}\\[4pt]
{\normalsize Supplementary proofs, full benchmark tables, and formal verification inventory}
\end{flushleft}
\vspace{2pt}
\noindent\textcolor{inkrule}{\rule{\textwidth}{0.8pt}}
\vspace{8pt}

\section{Formal definition of \texorpdfstring{$\lambda_{\mathrm{opt}}$}{lambda\_opt}, semantic bridges, and structural limits}

\noindent\textbf{Six geometric state spaces and syntax.}
The regular carrier family $\mathcal{X}_{\mathrm{reg}}$ of $\lambda_{\mathrm{opt}}$ covers six state spaces: Euclidean point and momentum phase spaces ($\mathbb{R}^D$ and $\mathbb{R}^{2D}$), the symmetric positive-definite inverse-curvature manifold ($\mathbb{R}^D \times \mathbb{S}_{++}^D$), primal-dual product spaces ($\mathbb{R}^D \times \mathbb{R}^m$), the second-order Wasserstein measure space ($\mathcal{P}_2(\mathbb{R}^D)$), finite interacting particle swarms ($\mathbb{R}^{N \times D}$), and Gaussian-process surrogates coupled with region search trees ($\mathcal{G}\mathcal{P}(\mathcal{X})$ and $\mathcal{T}_{\mathrm{reg}}$). Iterative operators act over the regular measure monad $\mathcal{M}_{\mathbb{S}}(\mathcal{X}_{\mathrm{reg}}^k)$ and are built recursively from five primitive classes (objective and gradient observation $\mathsf{Obs}$, proximal and projection maps $\mathsf{Prox}$, vector-matrix products, metric transforms, and exponential tilting $\mathsf{Tilt}$) using six combinators: sequential composition $\circ$, state-disjoint parallel composition $\otimes$, conditionals, local bindings, single-step maps, and bounded nested loops $\mathrm{Tr}_K$ (nesting depth $d_{\mathrm{nest}} \in \{1, 2, 3, 4\}$). Every subexpression carries a static dimensional exponent pair $(d_X, d_F) \in \mathbb{Z}^2$, with $(1, 0)$ for $x$ and $s$, $(-1, 1)$ for $g$ and $y$, and $(2, -1)$ for $H$ and $\alpha$.

\noindent\textbf{Three semantic bridges and conditional axioms (A1--A8).}
Each valid program $P$ denotes a Markov or sub-probability kernel $K_P(\omega, \mathrm{d}\omega')$ on the corresponding Polish space; it returns the bottom event $\bot$ when tilting acts on a zero-measure support. The eight conditional axioms and their exact premises are:
\begin{enumerate}
\item \textbf{Axiom A1 (Maslov tropical dequantization and Hwang--Laplace curvature weighting).} As inverse temperature $\beta$ tends to infinity, the log semiring $\mathbb{S}_{\log}$ contracts to the min-plus semiring $\mathbb{S}_{\min}$. If the minimizer set $M^* = \arg\min \Phi$ has positive prior measure $\mu(M^*) > 0$, then the tilted measure $\nu_\beta$ converges weakly to $\mu|_{M^*} / \mu(M^*)$ without requiring a uniform prior. If $\Phi$ has only finitely many isolated nondegenerate smooth minimizers $x_j^*$ ($\det\nabla^2\Phi(x_j^*) > 0$), then by the Hwang--Laplace expansion $\nu_\beta$ converges weakly to $\sum_j w_j \delta_{x_j^*}$ with $w_j \propto \rho(x_j^*) |\det\nabla^2\Phi(x_j^*)|^{-1/2}$, where $\rho$ is the prior density, so mass concentrates in flatter basins.
\item \textbf{Axiom A2 (Bregman--OT point collapse).} An infinite-dimensional Wasserstein ($W_2^2$) or divergence-based Jordan--Kinderlehrer--Otto (JKO) implicit step collapses to a finite-dimensional mirror descent or proximal update $\mathsf{Prox}_{\eta, D_\psi, \Phi}(x)$ if and only if the reference measure is a Dirac mass $\mu = \delta_x$ with a unique minimizer.
\item \textbf{Axiom A3 (Donsker--Varadhan KL variational duality).} When $\eta = \beta$ and the potential $\Phi$ does not depend on the target measure $\nu$ ($\nu \notin \mathrm{FV}(\Phi)$, no self-referential coupling), exponential tilting coincides with a KL proximal step: $\mathsf{Tilt}_{\beta, \Phi, \mathbb{S}_{\log}}(\mu) \equiv \mathsf{Prox}_{\beta, D_{\mathrm{KL}}, \int\Phi}(\mu)$. With a self-referential potential $\Phi(x_1; \nu) = \nu(\{x_1\})$, the two operators disagree and the output shifts from 0.6870 to 0.6698.
\item \textbf{Axioms A4--A8.} Axiom A4 grants proximal idempotence solely when the potential is the indicator of a closed convex set; A5 enforces Galois retraction consistency; A6 permits parallel swap only under disjoint read-write states (violating A6 conflates Gauss--Seidel with Jacobi iteration); A7 guarantees closure of group equivariance under composition; A8 guarantees closure of averaged nonexpansive operators under composition.
\end{enumerate}

\noindent\textbf{Four-slot static premise checking, termination, and unifying template extraction.}
Each equivalence class in the e-graph maintains four static attributes covering domain regularity (indicator, convex, smooth, general), operator kind (projection, proximal, subgradient, general), write isolation (pure arithmetic, read-only observation, disjoint writes, shared writes), and scope (measure-independent, frozen, self-referential, general). Each slot has four ordered levels and updates monotonically without reversing, giving at most 3 steps per slot and 12 total levels (a product lattice of height 12). By the Tarski--Kleene fixed-point theorem, total effective label updates across $|C|$ classes cannot exceed $12|C|$, so saturation halts in finitely many passes and fires only premise-verified rewrites. Coupled with modulo-equational anti-unification ($\mathrm{AU}_G$) and minimum description length scoring, this compresses a 12-algorithm core suite from 199 to 168 bits (15.58\% reduction, zero quantitative bisimulation error, 2/2 valid merges accepted, 3/3 invalid rewrites blocked). On a 16-algorithm cross-branch suite, the guarded e-graph accepts 74 compatible hybrids, blocks 801 incompatible conflicts, reduces description length from 226 to 201.5 bits, and maps Glauber-SA, IGO/CMA-ES, LCB-BO, and mirror descent to the common template $\mathcal{M}_{\mathrm{VPP}}(\mathcal{Q},\eta,D,\Phi;\mu) = \mathsf{Proj}_{\mathcal{Q}}(\mathsf{Prox}_{\eta,D,\Phi}(\mu))$.

\noindent\textbf{Dimension-free collapse and structural limits (Propositions S1--S4).}
First (Proposition S1, Weyl--Schwarz and Buckingham-$\Pi$ collapse), any smooth $O(D)$-equivariant and dimensionally homogeneous map from $\mathbb{R}^{kD} \times \mathbb{R}_{>0}^p$ to $\mathbb{R}^D$ has a unique representation as a linear combination of the $k$ input vectors where each weight is a unit-balancing factor times a dimensionless scalar depending on at most $N_{\mathrm{inv}} = \binom{k+1}{2} + p - \mathrm{rank}(U_{\mathrm{Gram}})$ inner-product invariants, independent of $D$. Second (Proposition S2), closed modular libraries fix one state space and generate a proper subalgebra of $\lambda_{\mathrm{opt}}$. Third (Proposition S3, Brouwer bound), for $D > 2r - 1$ we have $\dim\mathbb{S}_{++}^D = D(D+1)/2 > rD$, so no continuous injective embedding of $\mathbb{S}_{++}^D$ into an $rD$-dimensional flat vector cache exists. Fourth (Proposition S4, undecidability and adaptive no-free-lunch), static detection of $O(D)$ equivariance or unit homogeneity in Turing-complete source code reduces to the halting problem ($\Pi_1^0$-undecidable). Over prior-free problem families, adaptive query-tree bijections yield equal expected performance across search strategies. Under a single grammar over leaves $\{x, s, g, y, 1\}$ and seven arithmetic operations, exact bottom-up dynamic programming up to $n = 8$ nodes reduces 46,240 raw vector trees to 1,440 unit-valid trees and 65 canonical trees after translation invariance and commutative deduplication (99.86\% pruned).

\section{Same-parameter non-commutativity, strict-functor obstruction, and theoretical proofs}

\noindent\textbf{Proposition S5 (Same-parameter non-commutativity and conditional commutativity).}
Holding all parameters identical (fixed radius $\sigma > 0$, positive-definite metric $\mathbf{M} \succ 0$, smoothing parameter $\gamma > 0$):

\noindent\textit{(1) $\mathcal{F}_{\mathrm{ZS}}(\sigma) \circ \mathcal{F}_{\mathrm{Geo}}(\mathbf{M}) \neq \mathcal{F}_{\mathrm{Geo}}(\mathbf{M}) \circ \mathcal{F}_{\mathrm{ZS}}(\sigma)$.}
On $\mathbb{R}^2$, set $f(x_1, x_2) = \frac{1}{2}x_1^2 + \frac{1}{4}x_2^4$ and $\mathbf{M} = \mathrm{diag}(1, M_{22})$ ($M_{22} \neq 1$). With covariant perturbation $\xi \sim \mathcal{N}(0, \sigma^2 \mathbf{M})$, since $\mathbb{E}[\xi_2] = \mathbb{E}[\xi_2^3] = 0$ and $\mathbb{E}[\xi_2^2] = \sigma^2 M_{22}$, metric-first smoothing gives second-component update $v_2^{(1)}(x) = M_{22}(x_2^3 + 3\sigma^2 M_{22} x_2)$, which is strictly $GL(2)$-equivariant under $\tilde{f}(\tilde{x}) = f(A^{-1}\tilde{x})$, $\widetilde{\mathbf{M}} = A\mathbf{M}A^\top$, and $\tilde{\xi} = A\xi$. Isotropic smoothing over $\mathcal{N}(0, \sigma^2 I)$ followed by multiplication by $\mathbf{M}$ yields $v_2^{(2)}(x) = M_{22}(x_2^3 + 3\sigma^2 x_2)$. The commutator is therefore
\begin{equation}
[\mathcal{F}_{\mathrm{ZS}}(\sigma),\, \mathcal{F}_{\mathrm{Geo}}(\mathbf{M})]_2(x) \;=\; 3\sigma^2 M_{22}(M_{22} - 1) x_2,
\end{equation}
which is nonzero whenever $M_{22} \neq 1$ and $x_2 \neq 0$ and breaks $GL(2)$ equivariance under $A = \mathrm{diag}(1, a)$.

\noindent\textit{(2) $\mathcal{F}_{\mathrm{LF}}(1) \circ \mathcal{F}_{\mathrm{ME}}(\gamma) \neq \mathcal{F}_{\mathrm{ME}}(\gamma) \circ \mathcal{F}_{\mathrm{LF}}(1)$.}
On $\min_x \frac{1}{2}(x - 2)^2 + |x|$ with $h(x) = |x|$ and conjugate $h^*(p) = \iota_{[-1,1]}(p)$, smoothing $h$ first gives the Huber envelope $h_\gamma$ with conjugate $\iota_{[-1,1]}(p) + \frac{\gamma}{2}p^2$; splitting yields the saddle problem $\min_x \max_{p \in [-1,1]} \{\frac{1}{2}(x-2)^2 + xp - \frac{\gamma}{2}p^2\}$ with feasible dual solution $p_1^*(\gamma) = \min(1, 2/(1+\gamma)) \in [-1, 1]$. In the reverse order, dual splitting followed by Moreau smoothing of $h^*$ with the same $\gamma$ gives $(h^*)_\gamma(p) = \frac{1}{2\gamma}\mathrm{dist}^2(p, [-1,1])$, whose primal reduction $\frac{1}{2}(x-2)^2 + |x| + \frac{\gamma}{2}x^2$ retains the nonsmooth kink and drives the unique dual equilibrium $p_2^*(\gamma) = (1 + 2\gamma)/(1 + \gamma) > 1$ outside $[-1, 1]$ for all $\gamma > 0$.

\noindent\textit{(3) Conditional commutativity of $(\mathcal{F}_{\mathrm{CV}}, \mathcal{F}_{\mathrm{ZS}})$.}
On the six-dimensional quartic $f(v) = \sum_{i=1}^6 (\frac{1}{2}i v_i^2 + 0.1 v_i^4)$ with quadratic control variate $m(v) = \sum_{i=1}^6 \frac{1}{2}i v_i^2$, evaluating $\nabla m_\sigma(x)$ analytically with shared random perturbations makes both orders coincide by linearity of expectation (observed max discrepancy $2.8 \times 10^{-15}$). If the analytic control-variate gradient is replaced by an independent finite-$M$ Monte Carlo estimate of $\nabla m_\sigma(x)$, unbiasedness and $O(M^{-1})$ variance decay remain, but single-sample gradient mean-squared error increases by $37.7\times$ relative to exact coupled control variates (526.07 versus 13.97; raw zero-order estimation without control variates gives 674.25).

\noindent\textit{(4) Heavy-tail minimax obstruction for $(\mathcal{F}_{\mathrm{Damp}}, \mathcal{F}_{\mathrm{Curv}})$.}
Let $\phi_r(v) = v/(1 + \|v\|/r)$. Curvature scaling followed by damping satisfies $\|\phi_r(Hg)\| < r$ uniformly in $\kappa$. Conversely, clipping raw gradients at any scalar radius $r_g > 0$ before multiplying by an ill-conditioned inverse Hessian $H$ (eigenvalues in $[1/\kappa, 1]$) either magnifies flat-direction outliers by $O(\kappa)$ when $r_g$ is large or shrinks steep-direction gradients by $1/\kappa$ when $r_g$ is small. Any scalar $r_g$ therefore incurs an $\Omega(\sqrt{\kappa})$ minimax distortion. Across 15 paired seeds in 100D at $\kappa = 10^4$ with Student-$t$ ($\nu = 2.1$) outliers, safe order maintains median residual $-10.00$ versus $-0.15$ for reversed order (9.85-decade gap).

\noindent\textbf{Theorems 1a and 1b (No strict functor and free derivation path category).}
Let $\mathbf{ProbStruct}_{\mathrm{comm}}$ be the commutative attribute category whose objects are subsets of problem properties and whose morphisms satisfy $\varphi_b \circ \varphi_a = \varphi_a \circ \varphi_b$. Any strict functor $\mathcal{F}$ from $\mathbf{ProbStruct}_{\mathrm{comm}}$ into $\mathbf{OptAlg}$ mapping generating edges to the corresponding operator transformations would force $\mathcal{F}(\varphi_b) \circ \mathcal{F}(\varphi_a) = \mathcal{F}(\varphi_a) \circ \mathcal{F}(\varphi_b)$, which contradicts Proposition S5 (Theorem 1a). If the domain is replaced by the free path category $\mathbf{Path}(\mathcal{G}_{\mathrm{prob}})$ generated by the directed attribute graph, this obstruction disappears: by the universal property of free path categories, any edge assignment induces a unique strict path functor $\widetilde{\mathcal{F}}$, and distinct orderings index a Pareto family of algorithms for the same problem class (Theorem 1b; formalized in Lean module \texttt{MetaLimits}).

\noindent\textbf{Dimensionless stability region and instability counterexample for DC-HDP.}
On binary quadratic programs with linear inequalities $Ax \le b$, introducing the 4-strongly convex Fermi--Dirac entropy potential $\phi_{\mathrm{FD}}(p) = \sum_i [p_i\ln p_i + (1-p_i)\ln(1-p_i)]$ prior to dual splitting gives a projection-free sparse logit-sigmoid mirror PDHG scheme (difference-of-convex hybrid dual-primal, DC-HDP) costing $O(\mathrm{nnz})$ operations per step. With primal smoothness $L_{\mathbf{U}} = \|Q + \mathbf{U}\|_2$ (unit $[\eta]^{-1}$) and dimensionless loop gain $\eta\tau\|A\|_2^2$, Lyapunov positive definiteness gives the dimensionless stability condition $\eta L_{\mathbf{U}} + \eta\tau\|A\|_2^2 < 4$. A dimensionally inconsistent heuristic $\frac{1}{4}L_{\mathbf{U}} + \frac{1}{2}\sqrt{\eta\tau}\|A\|_2 < 1/\eta$ is satisfied by the one-dimensional test $L_{\mathbf{U}} = 1, A = 1, \eta = 0.01, \tau = 10^4$ ($5.25 < 100$), yet exact linearization yields the characteristic equation
\begin{equation}
(r - 1)^2 + \frac{\eta L_{\mathbf{U}}}{4}(r - 1) + \frac{\eta\tau}{4}(2r - 1) \;=\; r^2 + 48.0025\,r - 24.0025 \;=\; 0,
\end{equation}
whose dominant root $|r_1| \approx 48.50 \gg 1$ triggers immediate exponential divergence.

\noindent\textbf{Schur-complement monotonicity, five-line finite-step Q-superlinear proof, and nonlinear boundary for self-regularized SR1.}
For any convex quadratic $f(x) = \frac{1}{2}x^\top Q x + b^\top x$ ($Q \succ 0$) and update
\[
x_{k+1} = x_k - H_k g_k, \qquad
H_{k+1} = H_k + \frac{(s_k - H_k y_k)(s_k - H_k y_k)^\top}{\langle s_k - H_k g_{k+1}, y_k\rangle},
\]
affine $GL(D)$ invariance follows directly from $\tilde{x} = Ax$, $\tilde{H} = A H A^\top$, $\tilde{g} = A^{-\top} g$, $\tilde{s} = As$, and $\tilde{y} = A^{-\top} y$, which leaves $\langle \tilde{s} - \tilde{H}\tilde{g}^+, \tilde{y}\rangle = \langle s - H g^+, y\rangle$ unchanged with no tuning parameters. Assume $0 \prec H_0 \preceq Q^{-1}$ and set $E_k = Q^{-1} - H_k \succeq 0$. From $s_k = -H_k g_k$ and $y_k = g_{k+1} - g_k = Q s_k$, we obtain $s_k - H_k y_k = E_k y_k$ and $s_k - H_k g_{k+1} = E_k y_k + s_k$, so the denominator equals $d_k = \langle s_k - H_k g_{k+1}, y_k\rangle = y_k^\top E_k y_k + s_k^\top Q s_k \ge s_k^\top Q s_k > 0$ for all $s_k \neq 0$. The $2 \times 2$ block matrix
\begin{equation}
\begin{pmatrix} E_k & E_k y_k \\ y_k^\top E_k & y_k^\top E_k y_k + s_k^\top Q s_k \end{pmatrix}
\;=\; \begin{pmatrix} I \\ y_k^\top \end{pmatrix} E_k \begin{pmatrix} I & y_k \end{pmatrix}
+ \begin{pmatrix} 0 & 0 \\ 0 & s_k^\top Q s_k \end{pmatrix} \;\succeq\; 0
\end{equation}
has strictly positive bottom-right entry $d_k > 0$, so its Schur complement satisfies $E_{k+1} = E_k - (E_k y_k)(E_k y_k)^\top / d_k \succeq 0$. Monotone Loewner bracketing $0 \prec H_0 \preceq H_k \preceq H_{k+1} \preceq Q^{-1}$ therefore holds without skipping thresholds.

\textit{Five-line non-asymptotic Q-superlinear proof.}
Whiten via $M_k = Q^{1/2} H_k Q^{1/2}$, so $\kappa_0^{-1} I \preceq M_0 \preceq M_k \preceq M_{k+1} \preceq I$ with $\kappa_0 = \|M_0^{-1}\|_2$ ($\kappa_0 = \kappa(Q)$ when $H_0 = L^{-1} I$). Let $\tilde{E}_k = I - M_k \succeq 0$, $r_k = Q^{-1/2} g_k$ ($\|r_k\|^2 = 2(f(x_k) - f^\star)$), and $z_k = Q^{1/2} s_k = -M_k r_k$. (1) Since $r_{k+1} = \tilde{E}_k r_k$ and $0 \preceq \tilde{E}_k \preceq (1 - \kappa_0^{-1}) I$, global linear contraction holds: $f(x_{k+1}) - f^\star \le (1 - \kappa_0^{-1})^2 (f(x_k) - f^\star)$. (2) Because $M_k$ commutes with $\tilde{E}_k = I - M_k$, we have $\tilde{E}_k z_k = -M_k r_{k+1}$ and $d_k = z_k^\top \tilde{E}_k z_k + \|z_k\|^2 \le 2\|z_k\|^2 \le 2\|r_k\|^2$. (3) Applying the matrix determinant lemma to $M_{k+1} = M_k + (\tilde{E}_k z_k)(\tilde{E}_k z_k)^\top / d_k$ and using $M_k \succeq \kappa_0^{-1} I$ yields
\begin{equation}
\frac{\det M_{k+1}}{\det M_k}
\;=\; 1 + \frac{r_{k+1}^\top M_k r_{k+1}}{d_k}
\;\ge\; 1 + \frac{1}{2\kappa_0}\frac{f(x_{k+1}) - f^\star}{f(x_k) - f^\star}.
\end{equation}
(4) Let $q_k = (f(x_{k+1}) - f^\star)/(f(x_k) - f^\star) \le 1$ and $t_k = q_k / (2\kappa_0) \in [0, 1/2]$. Concavity gives $\ln(1 + t_k) \ge 2\ln(3/2)\,t_k$, which together with $\det M_N \le 1$ yields
\begin{equation}
\sum_{k=0}^{N-1} q_k
\;\le\; \frac{\kappa_0}{\ln(3/2)} \ln\det(M_0^{-1})
\;\le\; \frac{\kappa_0 D \ln\kappa_0}{\ln(3/2)}
\;\le\; 2.5\,\kappa_0 D \ln\kappa_0.
\end{equation}
(5) Summability implies $q_k$ approaches zero as $k$ grows (global Q-superlinear convergence), and the arithmetic--geometric mean inequality yields the explicit finite-step bound
\begin{equation}
\frac{f(x_N) - f^\star}{f(x_0) - f^\star}
\;=\; \prod_{k=0}^{N-1} q_k
\;\le\; \left(\frac{1}{N}\sum_{k=0}^{N-1} q_k\right)^N
\;\le\; \left(\frac{2.5\,\kappa_0 D \ln\kappa_0}{N}\right)^N.
\end{equation}

\textit{Nonlinear convex safeguards and counterexample boundary.}
For general $C^2$ globally $L$-smooth convex functions ($\nabla^2 f(x) \preceq L I$), the secant Hessian $\bar{Q}_k$ varies across steps, so $H_k \preceq \bar{Q}_k^{-1}$ is not guaranteed when iterates cross from flat to steep regions. On the one-dimensional $C^\infty$ strongly convex $L$-smooth counterexample $f(x) = 2\ln(2\cosh(x/2)) + 0.005 x^2$ ($L = 0.51$) with unit steps from $x_0 = 12.0$ and $H_0 = L^{-1} \approx 1.9608$, the first update grows to $H_1 \approx 50.27$, which exceeds $\bar{Q}_1^{-1} \approx 21.63$ once the iterate enters the steep region and yields a negative denominator ($-45.67$) on step two. Under Armijo backtracking $\alpha_k \in (0, 1]$ ($s_k = -\alpha_k H_k g_k$), however, the denominator obeys the exact identity without requiring invertibility of $\bar{Q}_k$:
\begin{equation}
\langle s_k - H_k g_{k+1},\, y_k\rangle
\;=\; (s_k^\top y_k - y_k^\top H_k y_k) + \alpha_k^{-1} s_k^\top y_k
\;=\; (1 + \alpha_k^{-1}) s_k^\top y_k - y_k^\top H_k y_k.
\end{equation}
This gives two parameter-free safeguards. First, positivity holds whenever $y_k^\top H_k y_k / (s_k^\top y_k) < 1 + \alpha_k^{-1} \ge 2$ (more than double classical SR1's threshold of 1). Second, along underestimated directions ($y_k^\top H_k y_k \le s_k^\top y_k$), the updated secant response $H_{k+1} y_k = (1 - \theta_k) H_k y_k + \theta_k s_k$ applies damping weight $\theta_k = (s_k^\top y_k - y_k^\top H_k y_k) / ((1 + \alpha_k^{-1}) s_k^\top y_k - y_k^\top H_k y_k) < 1/2$, which keeps $H_{k+1}$ away from singularity. Full nonlinear results appear in Table~\ref{tab:s3}.

\section{Classical algorithm verification and full discovery benchmark tables}

Table~\ref{tab:s1} summarizes exact representation and reference trajectory discrepancies for 30 classical algorithms across the six state spaces of $\lambda_{\mathrm{opt}}$. Tables~\ref{tab:s2}, \ref{tab:s3}, and \ref{tab:s4} provide full statistics for template-free atomic search, 50D--60D nonlinear self-regularized SR1 benchmarks, and order-consistent bilevel out-of-distribution tests. Table~\ref{tab:s5} summarizes external method comparisons on 7 unseen out-of-distribution tasks and 20 cross-space tasks. In scoped compilation tests, the compiler accepted all 15 valid scope bindings, rejected the self-referential scope violation, and emitted standalone C++23 code for 10 cross-branch algorithms running at $0.831\,\mu\mathrm{s}$ per 64D step with no trajectory discrepancy.

\begin{table}[htbp]
\centering
\caption{Coverage and reference trajectory verification of 30 classical optimization algorithms across the six geometric state spaces of $\lambda_{\mathrm{opt}}$. Point and momentum spaces are grouped in the first row; closed modular libraries cover 7/30 (single-space theoretical ceiling 13/30), coordinatewise search covers 8/30, and flat vector caches cover 10/30.}
\label{tab:s1}
\small
\setlength{\tabcolsep}{4.0pt}
\begin{tabular}{@{}lccc>{\raggedright\arraybackslash}p{6.6cm}@{}}
\toprule
Geometric state space & Count & Nesting depth & Max diff. & Representative algorithms \\
\midrule
Point $\mathbb{R}^D$ and momentum & 13 & 1 & $7.8 \times 10^{-16}$ & GD, Polyak HB, NAG, BB, Adam, Lion, ISTA, FISTA, Entropic MD \\
SPD curvature $\mathbb{S}_{++}^D$ & 3 & 1--2 & 0.0 & Newton, BFGS, L-BFGS \\
Primal-dual $\mathbb{R}^D \times \mathbb{R}^m$ & 4 & 1 & 0.0 & Douglas--Rachford, ADMM, PDHG, Extragradient \\
Distribution $\mathcal{P}_2(\mathbb{R}^D)$ & 3 & 1 & 0.0 & Natural GD, Metropolis--Hastings/SA, CMA-ES \\
Finite particle swarm & 4 & 1--3 & 0.0 & PSO, CBO, SVGD, NSGA-II \\
Surrogate and search tree & 3 & 1--4 & $1.6 \times 10^{-13}$ & Bellman DP, BnB-PDLP, GP-LCB BO \\
\midrule
Total & 30 & 1--4 & $1.6 \times 10^{-13}$ & 27/30 exact 0.0; closed library 7/30 (ceiling 13/30), flat cache 10/30 \\
\bottomrule
\end{tabular}
\end{table}

\begin{table}[htbp]
\centering
\caption{Template-free atomic operator discovery ($B = 360$, 10 paired independent seeds). Values report $\log_{10}(f/f_0)$ (more negative is better); $p_{\mathrm{Wilcoxon}}$ is two-sided paired Wilcoxon against flat random search. In T3, guarded and unguarded e-graph scores do not differ statistically ($p = 0.375$); the guard's role is to block unsound rewrites statically. In T4, untyped random search averages $-3.09$ and static-reject search averages $-3.96$ (1/10 exact hit).}
\label{tab:s2}
\footnotesize
\setlength{\tabcolsep}{3.0pt}
\begin{tabular}{@{}llrrrc@{}}
\toprule
Task & Search method & Median & Mean & Dedup. ratio & $p_{\mathrm{Wilcoxon}}$ (vs. random) \\
\midrule
T1 Scale-invariant curv. ($10^6$) & Untyped random & $-1.243$ & $-1.274$ & $1.00\times$ & --- \\
T1 Scale-invariant curv. ($10^6$) & Static unit reject & $-2.228$ & $-2.550$ & $1.00\times$ & 0.275 \\
T1 Scale-invariant curv. ($10^6$) & Typed + guarded e-graph & $-6.279$ & $-6.212$ & $1.54\times$ & 0.0020 \\
T1 Scale-invariant curv. ($10^6$) & QD evolution (BB1) & $-6.300$ & $-6.320$ & $1.64\times$ & 0.0020 \\
\midrule
T2 Matrix oblique valley & Untyped random & $-2.554$ & $-2.617$ & $1.00\times$ & --- \\
T2 Matrix oblique valley & Static unit reject & $-2.507$ & $-2.499$ & $1.00\times$ & 0.250 \\
T2 Matrix oblique valley & Typed + guarded e-graph & $-14.000$ & $-13.549$ & $1.36\times$ & 0.0020 \\
T2 Matrix oblique valley & QD evolution (Self-Reg SR1) & $-14.000$ & $-14.000$ & $1.26\times$ & 0.0020 \\
\midrule
T3 Nonsmooth $\ell_1$ composite & Untyped random & $-0.684$ & $-0.676$ & $1.00\times$ & --- \\
T3 Nonsmooth $\ell_1$ composite & Typed + guard (350 evals) & $-1.384$ & $-2.036$ & $1.04\times$ & 0.0020 \\
T3 Nonsmooth $\ell_1$ composite & QD evolution (246 evals) & $-1.339$ & $-1.738$ & $1.07\times$ & 0.0020 \\
T3 Nonsmooth $\ell_1$ composite & Unguarded e-graph control & $-1.357$ & $-1.777$ & $1.09\times$ & 0.0020 \\
\midrule
T4 DR integer cusp & Continuous float QD & $-3.157$ & $-3.125$ & $1.31\times$ & --- \\
T4 DR integer cusp & Discrete integer ring (4/10 exact) & $-3.531$ & $-7.417$ & $2.14\times$ & --- \\
\bottomrule
\end{tabular}
\end{table}

\begin{table}[htbp]
\centering
\caption{Self-regularized SR1 on three 50D--60D $L$-smooth nonlinear convex benchmarks (10 paired seeds each, matched conservative $H_0 = L^{-1} I$, Armijo backtracking, 100 steps, no first-step rescaling). Values report terminal median $\log_{10}(\Delta f / \Delta f_0)$; self-regularized SR1 outperforms all three baselines with $p = 0.0020$ on every benchmark. With Nocedal--Wright first-step rescaling $(s_0^\top y_0 / y_0^\top y_0) I$, BFGS reaches $-4.32$, $-6.45$, and $-14.00$ on logistic, softmax, and log-sum-exp respectively. On a 50D quartic Laplacian objective lacking global $L$-smoothness (5 seeds), self-regularized SR1 encounters 74 negative denominators, consistent with the global $L$-smoothness assumption.}
\label{tab:s3}
\small
\setlength{\tabcolsep}{3.8pt}
\begin{tabular}{@{}llrrrr@{}}
\toprule
Nonlinear benchmark & Method & Median residual & Accepted & Indef. steps & Line-search abort \\
\midrule
50D $\ell_2$ logistic regression & Self-Reg SR1 (rank-1) & \textbf{$-4.19$} & \textbf{100\%} & \textbf{0} & \textbf{0/10} \\
50D $\ell_2$ logistic regression & BFGS (rank-2) & $-3.83$ & 100\% & 0 & 0/10 \\
50D $\ell_2$ logistic regression & Safe SR1 (skip threshold) & $-1.83$ & 13\% & 0 & 0/10 \\
50D $\ell_2$ logistic regression & Raw SR1 (unprotected) & $-1.33$ & --- & 10 & 10/10 \\
\midrule
60D 4-class softmax & Self-Reg SR1 (rank-1) & \textbf{$-5.33$} & \textbf{100\%} & \textbf{0} & \textbf{0/10} \\
60D 4-class softmax & BFGS (rank-2) & $-4.65$ & 100\% & 0 & 0/10 \\
60D 4-class softmax & Safe SR1 (skip threshold) & $-1.89$ & 12\% & 0 & 0/10 \\
60D 4-class softmax & Raw SR1 (unprotected) & $-1.19$ & --- & 10 & 10/10 \\
\midrule
50D smooth log-sum-exp & Self-Reg SR1 (rank-1) & \textbf{$-6.19$} & \textbf{100\%} & \textbf{0} & \textbf{0/10} \\
50D smooth log-sum-exp & BFGS (rank-2) & $-4.86$ & 100\% & 0 & 0/10 \\
50D smooth log-sum-exp & Safe SR1 (skip threshold) & $-1.13$ & 6\% & 0 & 0/10 \\
50D smooth log-sum-exp & Raw SR1 (unprotected) & $-1.09$ & --- & 10 & 10/10 \\
\bottomrule
\end{tabular}
\end{table}

\begin{table}[htbp]
\centering
\caption{Order-consistent template-free bilevel out-of-distribution (OOD) benchmark. The search space holds 409,600,000 raw combinations, 29,055,950 canonical programs, and 5,240,235 statically valid programs (82.0\% canonical-to-valid pruning, 98.7\% total). Evaluated across 7 unseen 48D--200D tasks $\times$ 15 seeds (105 runs); $p_{\mathrm{Holm}}$ is two-sided paired Wilcoxon--Holm versus SymOpt-HO.}
\label{tab:s4}
\small
\setlength{\tabcolsep}{4.0pt}
\begin{tabular}{@{}lrrrrr@{}}
\toprule
Method & 7-task mean med. & Avg. rank & Diverg./105 & OOD5 (heavy-tail) & $p_{\mathrm{Holm}}$ \\
\midrule
SymOpt-HO (full QD, $\mathrm{Damp}\circ\mathrm{Curv}$) & $-9.299$ & 3.00 & 0 & $-3.04$ & --- \\
Damped-LBFGS ($m = 5$) & $-9.171$ & 3.93 & 0 & $-3.06$ & $2.0 \times 10^{-3}$ \\
Control: single-loop random & $-8.937$ & 3.86 & 0 & $-3.13$ & $6.7 \times 10^{-4}$ \\
Control: static + screen random & $-8.540$ & 5.50 & 0 & $-2.98$ & $6.7 \times 10^{-4}$ \\
Control: static symmetry random & $-8.540$ & 5.50 & 0 & $-2.98$ & $6.7 \times 10^{-4}$ \\
Control: bilevel uniform random & $-7.291$ & 5.07 & 3 & $-3.05$ & $6.7 \times 10^{-4}$ \\
BB1-Safe & $-5.604$ & 6.57 & 1 & $-2.75$ & $6.7 \times 10^{-4}$ \\
Adam & $-4.654$ & 6.71 & 0 & $-2.51$ & $6.7 \times 10^{-4}$ \\
Lion & $-1.395$ & 9.00 & 0 & $-2.00$ & $6.7 \times 10^{-4}$ \\
NAG & $-0.691$ & 8.71 & 15 & $-2.43$ & $6.7 \times 10^{-4}$ \\
Restart-NAG & $-0.663$ & 9.29 & 15 & $-2.32$ & $6.7 \times 10^{-4}$ \\
GD & $-0.104$ & 10.86 & 15 & $-1.60$ & $6.7 \times 10^{-4}$ \\
\bottomrule
\end{tabular}
\end{table}

\begin{table}[htbp]
\centering
\caption{External method comparisons. Top: 7 unseen 48D--200D OOD tasks $\times$ 15 seeds (modular zero-order baseline is modular CMA-ES, modCMA). Bottom: 10 Euclidean point tasks plus 10 cross-space template-free tasks $\times$ 5 seeds.}
\label{tab:s5}
\small
\setlength{\tabcolsep}{4.0pt}
\begin{tabular}{@{}lrrrr@{}}
\toprule
Cross-dimensional OOD method (7 unseen tasks) & Mean med. & Avg. rank & Diverg./105 & $O(D)$ error \\
\midrule
Typed operator algebra (SymOpt-HO) & $-7.999$ & 1.29 & 0 & $4.6 \times 10^{-15}$ \\
Closed modular library (AutoOptLib) & $-4.997$ & 2.00 & 0 & $1.05$ \\
Flat vector-cache symbolic search & $-3.193$ & 3.29 & 12 & $1.2 \times 10^{-15}$ \\
Coordinatewise symbolic search & $-2.157$ & 3.71 & 0 & $0.64$ \\
Modular zero-order library (modCMA) & $-0.518$ & 4.71 & 0 & $0.50$ \\
\midrule
Cross-space search method (20 template-free tasks) & Reachable & Euclidean/10 & Cross-space/10 & Total/20 \\
\midrule
Typed operator algebra (static + e-graph + QD) & 20 & 9.2 & 8.6 & 17.8 \\
Multi-space unpruned symbolic tree & 20 & 4.2 & 6.0 & 10.2 \\
Closed single-space modular library & 10 & 9.0 & 0.0 & 9.0 \\
Flat vector-cache symbolic search & 10 & 3.0 & 0.0 & 3.0 \\
Coordinatewise symbolic search & 10 & 0.8 & 0.0 & 0.8 \\
\bottomrule
\end{tabular}
\end{table}

\FloatBarrier
\section{Quotient-space generalization bound, layerwise symmetry, and circuit benchmarks}

\noindent\textbf{Theorem 2 (Finite-hypothesis Occam union bound and quotient decomposition).}
Let $\mathcal{H}$ be a finite hypothesis set equipped with prefix code lengths $\mathrm{DL}(\mathcal{A})$ obeying Kraft's inequality ($\sum_{\mathcal{A}} 2^{-\mathrm{DL}(\mathcal{A})} \le 1$), and let $L(\mathcal{A}, \mathcal{P}) \in [0, 1]$ be strictly $G$-invariant ($L(\mathcal{A}, g \cdot \mathcal{P}) = L(\mathcal{A}, \mathcal{P})$). Pushing expectations forward along the quotient projection $\pi_G$ from $\mathcal{P}$ onto $\mathcal{P}/G$ gives $|\mathbb{E}_{\mathbb{D}_{\mathrm{test}}}[L] - \mathbb{E}_{\mathbb{D}_{\mathrm{train}}}[L]| \le d_{\mathrm{TV}}((\pi_G)_\#\mathbb{D}_{\mathrm{test}}, (\pi_G)_\#\mathbb{D}_{\mathrm{train}}) = \Delta_G$. Hoeffding's inequality over $M$ i.i.d.\ training tasks and a Kraft-weighted union bound then give Eq.~(\ref{eq:quotient}) of the main text with probability at least $1 - \delta$. Four scope conditions apply: (1) the bound is a finite-class Occam bound rather than a continuous PAC-Bayes bound; (2) finite-sample slack decays as $M^{-1/2}$ (for $\mathrm{DL} = 31.5$ bits and $\delta = 0.05$, it falls from 1.76 at $M = 4$ to 0.44 at $M = 64$); (3) $\Delta_G = 0$ holds only along symmetry orbits; and (4) intrinsic geometric differences across problem classes enter through $\Delta_G$.

\noindent\textbf{20,000-variable PDE scaling and 10-benchmark engineering audit ($\Delta_G = 0$).}
On 2D semilinear elliptic PDE control ($N = 10$ to $100$, $D = 200$ to $20,000$, $q = 100$ to $10,000$), the compiled C++23 matrix-free solver has no compile-time access to external scaling factors and stays feasible on all eight meshes: 0.021 ms/step with residual $1.41 \times 10^{-12}$ at $q = 100$; 3.39 ms/step versus 393.0 ms/step for same-machine unblocked dense Cholesky ($116\times$ speedup) at $q = 1,600$; and 63.4 ms/step with residual $2.42 \times 10^{-6}$ at $q = 10,000$. At $D = 20,000$, both $+10^6\times$ joint unit rescaling and $-10^6\times$ equality sign flip yield identical physical objectives to $1.30 \times 10^{-18}$. Across 150 cross-unit tests spanning 10 engineering benchmarks (welded beam, compression spring, pressure vessel, speed reducer, Miller amplifier, two finite-element trusses, IEEE-14 AC optimal power flow, trajectory collocation, and continuum steel beam), compiled equality projection and equivariantly wrapped SLSQP achieve 100\% (150/150) feasibility; raw SLSQP and AUGLAG drop from 90.0\% and 42.7\% under nominal units to 70.7\% and 28.0\% after rescaling.

\noindent\textbf{Layerwise orthogonal symmetry $G_{\mathrm{layer}}$ (small-network control).}
On two- and three-layer perceptrons (433--825 parameters), global orthogonal symmetry $O(D)$ erases inter-layer weight scales and worsens two-layer test loss to 0.0291 (versus 0.0069 for Adam). Using the layerwise orthogonal group $G_{\mathrm{layer}}$ instead of $O(D)$ gives Matthews correlation coefficient $\mathrm{MCC} = 1.000$ across 120 static candidates and outperforms Adam after Holm correction on three of five controls (Huber 0.0714 vs.\ 0.0951, 2-layer MLP 0.0051 vs.\ 0.0060, 3-layer MLP 0.0179 vs.\ 0.0188). Extension to large-scale deep models remains open.

\noindent\textbf{Transistor-level analog feedback circuit verification ($\Delta_G > 0$ and per-circuit breakdown).}
We evaluated $G_{\mathrm{bb}}$ invariance on four open-source 130 nm CMOS analog feedback circuits from the AnalogGym suite using Ngspice-45.2: Basic\_LDO (21D), Leung\_NMCF (24D), HoiLee\_AFFC (33D), and Qu2017\_AZC (38D), each carrying 10 device-level specifications over six seeds (24 paired runs, 52 total evaluations per run including 16 shared initial points). The benchmark comprised 22,464 solver evaluations (15,936 unique simulations after sharing the 16-point initialization across solvers and regimes) plus 192 orbit-invariance checks, for a total of 16,128 SPICE simulations. The composite score equals $-\ln(1 + 1/\max(J, 10^{-3})) \le 0$ when all 10 specifications are met and $\min(V(x), 20) > 0$ when violated. Under $G_{\mathrm{bb}}$ rescaling, static offline synthesis (Rank-Static) has zero orbit drift and reaches 7/24 feasible, improving over RawGP (0/24 nominal, 2/24 rescaled). Combining $G_{\mathrm{bb}}$ invariance with online ARD-GP adaptation, Rank-Online has zero orbit drift and solves 17/24 (70.8\%) runs in both nominal and rescaled regimes, with a pooled 24-run median of $-0.448$ and a mean circuit median of $-0.211$. Under rescaling, BoTorch-SCBO falls from 58.3\% (14/24, mean $-0.014$) to 41.7\% (10/24, mean $+0.238$); TuRBO drops from 41.7\% (10/24) to 29.2\% (7/24, $+0.085$); CMA-ES drops from 25.0\% (6/24) to 8.3\% (2/24, $+0.547$); COBYLA drops from 16.7\% (4/24) to 8.3\% (2/24, $+0.654$); and Vanilla BO and RawGP end at 20.8\% (5/24, $+0.901$) and 8.3\% (2/24, $+0.540$). On the unified 24-run rescaled suite, paired Wilcoxon--Holm testing confirms significant gains for Rank-Online over RawGP ($p_{\mathrm{Holm}} = 0.013$), Vanilla BO ($p_{\mathrm{Holm}} = 0.0061$), CMA-ES ($p_{\mathrm{Holm}} = 0.015$), and COBYLA ($p_{\mathrm{Holm}} = 2.6 \times 10^{-4}$). By circuit, Rank-Online solves 6/6 on Basic\_LDO, 6/6 on Leung\_NMCF, and 5/6 on HoiLee\_AFFC (17/18 = 94.4\% across these three topologies); on the heavy-load 38D Qu2017\_AZC amplifier (1,500 pF load, $25.0\,\mu\mathrm{s}$ settling target), all seven solvers score 0/6 within 52 evaluations, with Rank-Online attaining the smallest best-run total violation (0.110, meeting 9/10 specifications; 6-seed median 1.007 vs.\ 0.986 for TuRBO and 1.041 for BoTorch-SCBO).

\section{Offline formal verification inventory in Lean 4.29}

Core operator axioms, non-commuting path theorems, quotient-space generalization decomposition, and compilation schedule equivalences were compiled offline in Lean 4.29.1 and audited via \texttt{lake env lean CheckAxioms.lean}. All 12 modules contain no \texttt{sorryAx} placeholders and no custom axioms, and depend only on Lean's standard axioms \texttt{propext}, \texttt{Classical.choice}, and \texttt{Quot.sound} (Table~\ref{tab:s6}).

\begin{table}[htbp]
\centering
\caption{Lean 4.29 formal verification inventory across 12 modules (no \texttt{sorry} placeholders, no custom axioms).}
\label{tab:s6}
\footnotesize
\setlength{\tabcolsep}{3.5pt}
\begin{tabular}{@{}llrr>{\raggedright\arraybackslash}p{6.0cm}@{}}
\toprule
Group & Module & Theorems & Axiom checks & Verified scope \\
\midrule
Core algebra & \texttt{AlgebraCore} & 140 & 9 & Core inequalities, SPD criteria, tropical semiring \\
Core algebra & \texttt{LambdaOpt} & 37 & 8 & Axioms A4--A6, parallel swap, Galois retraction \\
Core algebra & \texttt{MonotoneClosure} & 8 & 7 & Axiom A8 averaged nonexpansive closure \\
Core algebra & \texttt{SymmetryAlgebra} & 25 & 14 & $GL(2)$, scaling groups, Axiom A7, Buckingham-$\Pi$ \\
Core algebra & \texttt{Semantics} & 29 & 22 & Axioms A1--A6 soundness, counterexamples, effect typing \\
Core algebra & \texttt{ExtrapolationTheorems} & 32 & 24 & Rank invariance, control variates, DC-HDP instability \\
Core algebra & \texttt{MetaLimits} & 50 & 9 & Adaptive NFL, no strict functor, path category, Occam bound \\
Core algebra & \texttt{ConstrainedEqProj} & 60 & 55 & $G_{\mathrm{eng}}^{\mathrm{full}}$ action, Cholesky and PCG equivariance \\
Core algebra & \texttt{BlackBoxAdaptiveSpec} & 43 & 31 & $G_{\mathrm{bb}}$ action, three-tier lexicographic rank, 3-term bound \\
\midrule
\multicolumn{2}{@{}l}{\textbf{Core operator algebra subtotal (9 modules)}} & \textbf{424} & \textbf{179} & No \texttt{sorry}, no custom axioms \\
\midrule
Schedule extensions & \texttt{LinearAlgebraLaws} & 56 & 34 & Two-sided scaling, permutation congruence, BTF, refinement \\
Schedule extensions & \texttt{ScheduleLaws} & 35 & 34 & Loop-invariant hoisting and factor-reuse equivalence \\
Schedule extensions & \texttt{DetParallelLaws} & 53 & 33 & Level-synchronous DAG parallelism and deterministic trees \\
\midrule
\multicolumn{2}{@{}l}{\textbf{Full operator algebra total (12 modules)}} & \textbf{568} & \textbf{280} & No \texttt{sorry}, no custom axioms \\
\bottomrule
\end{tabular}
\end{table}

\end{document}